\documentclass{compositio}
\usepackage{amsmath, amsthm, amssymb, amsfonts, mathrsfs, ascmac, amscd}

\usepackage{graphicx} % Required for inserting images
\usepackage{enumerate}
\usepackage {framed,color}
\definecolor{shadecolor}{gray}{0.85}
\allowdisplaybreaks
\usepackage{tikz}
\usepackage[colorlinks=true, citecolor=black, linkcolor=black, urlcolor=black]{hyperref}

\usepackage{amsthm}
\usepackage{enumitem}
\usepackage{diagbox}
\usepackage{mathtools}
\mathtoolsset{showonlyrefs=true} % または showonlyrefs
\usepackage[nameinlink]{cleveref}
\usepackage{url}

\usepackage{longtable}
\usepackage[format=plain, font=normalsize %,labelfont=bf
]{caption} 

\newtheorem{theorem}{Theorem}[section]
\newtheorem{lemma}[theorem]{Lemma}
\newtheorem{proposition}[theorem]{Proposition}
\newtheorem{corollary}[theorem]{Corollary}

\theoremstyle{definition}

\theoremstyle{remark}
\newtheorem{remark}[theorem]{Remark}
\numberwithin{equation}{section}

\newcommand{\Z}{\mathbb{Z}}
\newcommand{\Q}{\mathbb{Q}}
\newcommand{\R}{\mathbb{R}}
\newcommand{\C}{\mathbb{C}}

\newcommand{\rT}{\mathrm{T}}
\newcommand{\calC}{\mathcal{C}}
\newcommand{\Ar}{\mathrm{Ar}}
\newcommand{\Der}{\operatorname{Der}}
\newcommand{\Ker}{\operatorname{Ker}}
\renewcommand{\Im}{\operatorname{Im}}

\newcommand{\id}{\mathrm{id}}
\newcommand{\pr}{\mathrm{pr}}

\newcommand{\twi}{\operatorname{Twist}}
\newcommand{\CorH}{\mathrm{Cor}_{\mathcal{H}}}
\newcommand{\CLie}{\mathcal{CL}ie}

\newcommand{\KZB}{\mathrm{KZB}}

\newcommand{\ad}{\operatorname{ad}}
\newcommand{\Aut}{\operatorname{Aut}}
\newcommand{\dR}{\mathrm{dR}}

\renewcommand{\Re}{\mathrm{Re}}

\newcommand{\End}{\mathrm{End}}

\newcommand{\BL}{\mathrm{BL}}

\newcommand{\vol}{\mathrm{vol}}
\newcommand{\Zag}{\mathrm{Zag}}
\newcommand{\gr}{\mathrm{gr}}

\newcommand{\Or}{\mathrm{Or}}
\newcommand{\red}{\mathrm{red}}
\DeclareMathOperator{\dec}{dec}

\title[]{Hodge correlator twistor connection and the elliptic KZB connection over a once-punctured elliptic curve}
\author{
Hisatoshi Kodani
} 
\email{kodani@imi.kyushu-u.ac.jp} 
\address{
Institute of Mathematics for Industry,
Kyushu University
744, Motooka, Nishi-ku, Fukuoka, 819-0395, Japan}

\date{\today}


\begin{abstract} 
The Hodge correlator twistor connection, introduced by Goncharov, is a connection associated with a smooth
family of projective complex curves with marked sections.
Its restriction to the product of the base space and the twistor line is flat, and its connection one-form is called the Hodge correlator class.
The connection encodes the variation of real mixed Hodge structures on
the pronilpotent fundamental groups of the punctured fibers.
In this paper, we show that a specialization of the Hodge correlator class associated to a family of elliptic curves with sections yields the Brown--Levin presentation of the elliptic KZB connection one-form over a once-punctured elliptic curve.
\end{abstract}

\begin{document}

\maketitle
{\small 
\tableofcontents
} 

\section{Introduction}

Let $p\colon X\to B$ be a smooth family of complex projective curves, $S\subset X$ a divisor smooth over $B$, $s_0$ a component of $S$, and $v_0$ a nonvanishing section of $T_{s_0}X_{/B}$.
The Hodge correlator twistor connection $\nabla_{\mathbf{G}}=\mathbf{d}+d_{\mathbb C^2}+\mathbf{G}$, associated with $(X, S,v_0)$, is a connection over $B \times \C^2$ introduced by Goncharov \cite{Gon19}. Its restriction to the product of $B$ and the twistor line is flat and describes the variation of real mixed Hodge structures on the pronilpotent fundamental groups $\pi_1^{\mathrm{nil}}(X_b-S_b,v_0(b))$ of the fibers. Its connection one-form $\mathbf G$, taken relative to the flat (Gauss--Manin) structure of the underlying local system, is the Hodge correlator class. The class $\mathbf{G}$ is defined as the generating function of certain Feynman integrals over plane trivalent trees; 
it can be interpreted as the tree-level part of the perturbative expansion of a quantum field theory.
Remarkably, this generating function automatically satisfies the Maurer--Cartan equation on the product of $B$ and the twistor line.

From now on, we focus on the case of an elliptic curve $E_{\tau}=\C/(\Z\oplus \Z \tau)$ with a fixed $\tau$ in the upper half-plane $\mathfrak{h}$. There is another flat connection over a once-punctured elliptic curve $E_{\tau}^\times \coloneqq E_{\tau} - \{0\}$, called the (universal) elliptic Knizhnik--Zamolodchikov--Bernard connection (elliptic KZB connection for short) constructed independently by Calaque, Enriquez and Etingof \cite{CEE09} and
by Levin and Racinet \cite{LeRa07}.
It describes the variation of real mixed Hodge structures on the pronilpotent fundamental groups of once-punctured elliptic curves \cite{Hai20}. The elliptic KZB connection can be regarded as an elliptic analogue of the classical KZ connection.

Both connections describe variations of real mixed Hodge structures on the pronilpotent fundamental groups of once-punctured elliptic curves, but their appearance is quite different.
The elliptic KZB connection one-form has an explicit description in terms of a meromorphic Jacobi form \cite{Hai20, Mat16}, whereas the Hodge correlator class is defined by Feynman integrals indexed by  plane trivalent trees decorated by cyclic words in the vector space spanned by the punctures and the harmonic one-forms on the fiber. This raises the question of how the Jacobi form in the elliptic KZB connection one-form arises from the Hodge correlator class.

In this paper, we answer this question by computing a specialization of the Hodge correlator class. Consider the family $E_\tau\times E_\tau\to E_\tau$ given by projection onto the first factor, with the zero and diagonal sections. Over each point $\xi\in E_\tau^\times$, the zero and diagonal sections determine the marked points $0$ and $\xi$ on the fiber, respectively.
Let $\mathbf{G}'$ denote the restriction of the associated Hodge correlator class to the direct product of base space and the twistor line parametrized by $u \in \C$. Specializing at $u=1$ and applying the map $\bar\kappa_\xi$ (see \eqref{eq:bar_kappa} in Section~\ref{sec:main}) induced by special derivations gives a completed free Lie algebra valued one-form $\bar\kappa_\xi(\mathbf G'|_{u=1})$.

Our main result (Theorem~\ref{thm:main}) expresses the specialization $\bar\kappa_\xi(\mathbf G'|_{u=1})$ of the Hodge correlator class in terms of the Eisenstein--Kronecker--Lerch series $K_1(\eta, \xi,1)$. More concretely, denoting $\xi=s+r\tau$, we obtain
\begin{equation}\label{eq:main}
\bar\kappa_\xi(\mathbf G'|_{u=1})
=2\pi i\,\mathsf t\,dr
-\mathsf t K_1(\mathsf t,\xi,1)\cdot\mathsf a\,d\xi.
\end{equation}
Here, $\mathsf{t}$ and $\mathsf{a}$ are the free Lie algebra generators specified in Theorem~\ref{thm:main}, and the series in $\mathsf{t}$ acts on $\mathsf{a}$ through $\ad(\mathsf t)$. 
This computation combines Goncharov's method for obtaining the
generating function of depth-one Hodge correlators for an elliptic
curve \cite{Gon19} with an explicit analysis of the cyclic words
contributing to $\bar\kappa_\xi(\mathbf G'|_{u=1})$.

As a consequence of Theorem~\ref{thm:main}, we obtain the equality
\[
\bar\kappa_\xi\bigl(\mathbf G'|_{u=1}\bigr)
= -\omega_\KZB^\BL
\]
on $E_\tau^\times$ under an identification of the two completed free
Lie algebras (Corollary~\ref{cor:main}) where $\omega_\KZB^\BL$ denote the Brown--Levin presentation of the
elliptic KZB connection one-form.
To relate the formula \eqref{eq:main} with the connection one-form $\omega_\KZB^\BL$, we use the relation
between the meromorphic Jacobi form studied by Zagier \cite{Zag91}
and the Eisenstein--Kronecker--Lerch series described explicitly in Bannai--Kobayashi \cite{BK10}.

The present article is organized as follows.
Section~\ref{sec:preliminaries} reviews cyclic words, decorated plane
trivalent trees, and the construction of the Hodge correlator twistor
connection. It also recalls special derivations and the analytic
preliminaries for the comparison with the elliptic KZB connection.
In Section~\ref{sec:main}, we compute the contributions of the relevant
cyclic words and use them to compare the image of the specialized
Hodge correlator class with the Brown--Levin presentation of the elliptic KZB connection form.
% The appendix records an identity for iterated commutators used in the proof.
\section{Preliminaries}\label{sec:preliminaries}

\subsection{Cyclic words}\label{subec:cyclic_words}
To fix the notation, we briefly summarize the basic notions of cyclic words following \cite[Section~1.6]{Gon19} and \cite[Section~7]{Reu93}.

\subsubsection{Cyclic words}\label{subsubsec:cyclic_words}
Let $\mathcal{S}^*$ be the free monoid on a set $\mathcal{S}$. Two  words $s$ and $s'$ in $\mathcal{S}^*$ are said to be equivalent if $s=xy$ and $s' = yx$ for some words $x ,y \in \mathcal{S}^*$. An equivalence class of words in $\mathcal{S}^*$ is called a \emph{cyclic word}. For a word $u$ of length $m \geq 1$, let  $|\Aut([u])|$ be the order of the stabilizer of $u$ under the action of $\Z/m\Z$ by cyclic rotation. For example, if $a, b \in \mathcal{S}$ are distinct, the cyclic word represented by $aabaab$ has two automorphisms.

\begin{remark}
\begin{enumerate}
\item In \cite[Section~7]{Reu93}, the equivalent words are said  to be   \emph{conjugate},  and their equivalence classes are called \emph{conjugacy classes},  \emph{circular words}, or   \emph{necklaces}.
\item  We use the order of the rotation stabilizer as the automorphism count in the factor $1/|\Aut(W)|$ appearing in the Hodge correlator class of \cite[Section~7.2]{Gon19}.
\end{enumerate}
\end{remark}

\subsubsection{Cyclic envelope}\label{subsubsec:cyclic_envelope}

For an associative algebra $A$ over a field $k$ with an augmentation map $\epsilon\colon  A \to k$,  the \emph{cyclic envelope} of $A$ is defined as the quotient vector space $\mathcal{C}(A)\coloneqq A^{+}/[A^{+},A^{+}]$ where $A^{+}\coloneqq  \Ker \epsilon$ is the augmentation ideal. 
The cyclic envelope of the free associative algebra $k\langle \mathcal{S} \rangle$ on $\mathcal{S}$, with its standard augmentation that sends each generator in $\mathcal{S}$ to zero, has a basis indexed by the cyclic words of positive length in $\mathcal{S}$.
For a basis element $W \in \mathcal{C}(k\langle \mathcal{S}\rangle)$ corresponding to a cyclic word $w$ in $\mathcal{S}$, set $|\Aut(W)|\coloneqq |\Aut(w)|$.

For a finite-dimensional vector space $V$ over a field $k$, the tensor algebra $\rT(V)$ of $V$ is defined as $\rT(V)=\bigoplus_{m\geq 0} V^{\otimes m}$ where $V^{\otimes 0}\coloneqq k$. In particular, the cyclic envelope $\mathcal{C}(\rT(V))$ of the tensor  algebra $\rT(V)$ is denoted by $\mathcal{C}\rT(V)$. The equivalence class represented by $v_0\otimes v_1 \otimes \cdots \otimes v_m$ in $\calC \rT(V)$ is denoted by $(v_0\otimes v_1 \otimes \cdots \otimes v_m)_{\calC}$.
 
\subsection{Decorated plane trivalent trees}\label{sec:dec_tree}
Following \cite[Section~3.2]{Gon19}, we recall decorated plane trivalent trees and their orientation torsors which are used to construct the Hodge correlators. 

\subsubsection{Plane trivalent trees}
Throughout, a \emph{tree} is a finite connected acyclic graph with at least one edge. A univalent vertex of a tree is called an \emph{external vertex} and a vertex of valence at least two is called an \emph{internal vertex}. Edges of a tree consist of \emph{external edges}, i.e., the ones incident to an external vertex, and \emph{internal edges}, i.e., edges whose endpoints are both internal vertices. A tree is \emph{trivalent} if every internal vertex has valence three. A trivalent tree is also called a \emph{uni-trivalent tree}. A trivalent tree with $m+1$ external vertices has $2m-1$ edges. A \emph{plane tree} is a tree embedded in the plane.

\subsubsection{Plane trivalent trees decorated by cyclic words}
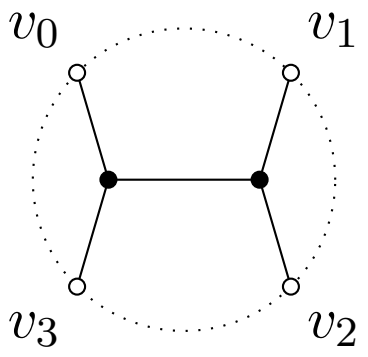
\begin{figure}[h]
% \captionsetup{margin=2cm}
 \centering
\begin{tikzpicture}
% The first scope describes the left-hand side of the figure
\begin{scope}
% draw outer circle
\draw[dotted] (0,0) circle (1cm);
% draw S-labeled vertices in 1,4,7
\foreach \a in {0,1,2,3}{
\draw (-\a*360/4 +135: 1.4cm) node{$v_{\a}$};
}
\draw (-0.5,0) -- (0.5,0);
\draw (1*360/4 + 45 : 1cm) -- (-0.5,0);
\draw (2*360/4 + 45 : 1cm) -- (-0.5,0);
\draw (3*360/4 + 45 : 1cm) -- (0.5,0);
\draw (4*360/4 + 45 : 1cm) -- (0.5,0);
% draw external vertices on outer circle
\foreach \a in {1,2, 3, 4}{
\draw[fill=white] (\a*360/4 + 45 : 1cm) circle (1.5pt);
}
\draw[fill=black] (-0.5,0) circle (1.5pt);
\draw[fill=black] (0.5,0) circle (1.5pt);
\end{scope}
\end{tikzpicture}
\caption{
A plane trivalent tree decorated by  $W=(v_0 \otimes v_1 \otimes v_2 \otimes v_3)_{\calC}$
}
\label{fig:dec_cyclic_word}
\end{figure}

A \emph{decoration} of a tree $T$ by elements of a set $R$ is a map $\{\text{external vertices of } T\} \to R$. 
We decorate the external vertices of a plane tree by the letters of a cyclic word, as follows. Let $V$ be a finite-dimensional vector space and $\calC\rT(V)$ be the cyclic envelope as in Section~\ref{subsubsec:cyclic_envelope}. Let $W =(v_0 \otimes v_1 \otimes \cdots \otimes v_m)_{\calC}$ with $v_0, v_1, \ldots, v_m \in V$ be a degree $m+1$ decomposable cyclic element. The chosen orientation of the plane induces a cyclic order on the external vertices. In this paper, the cyclic order of the external vertices is assumed to be clockwise as in \cite{Gon19}. A plane tree $T$ is said to be decorated by $W$ if the external vertices are labelled by $v_0,\ldots, v_m$ in the prescribed  cyclic order, as shown in Figure~\ref{fig:dec_cyclic_word}.

\subsubsection{Orientation torsor of a plane trivalent tree}
For a finite set $\mathcal{X}=\{x_1, \ldots, x_{|\mathcal{X}|}\}$, there is a $\Z/2\Z$-torsor $\mathrm{or}_{\mathcal{X}}$ called the \emph{orientation torsor} whose elements are represented by expressions of the form  $\pm x_1 \wedge \cdots \wedge x_{|\mathcal{X}|}$  subject to the relation below for every  permutation $\sigma \in S_{|\mathcal{X}|}$ on the set $\mathcal{X}$, $
    \operatorname{sgn}(\sigma) x_{\sigma(1)} \wedge \cdots \wedge x_{\sigma(|\mathcal{X}|)} = x_1 \wedge \cdots \wedge x_{|\mathcal{X}|}$.
The orientation torsor $\mathrm{or}_{\mathcal{X}}$ consists of two equivalence classes represented respectively by $x_1 \wedge \cdots \wedge x_{|\mathcal{X}|}$ and $ - x_1 \wedge \cdots \wedge x_{|\mathcal{X}|}$. 

For a plane  tree $T$, the \emph{orientation torsor} $\mathrm{or}_{T}$ of $T$ is defined as the orientation torsor of the set of edges of $T$. A plane trivalent tree $T$ has the canonical orientation induced from the chosen orientation of the plane as follows. 
Choose an external edge $E_1$ as the root edge and traverse the oriented boundary of a small neighbourhood of $T$, starting at the tip of $E_1$.
List the remaining edges in the order in which they are first encountered.
This ordering defines an element $\mathrm{Or}_T \in \mathrm{or}_T$, called the \emph{canonical orientation} of $T$.
It is independent of the choice of root edge of $T$ by  \cite[Lemma~4.3.1]{KoTe24}.

\subsection{Hodge correlator twistor connection}
Following \cite[Section~7]{Gon19}, we recall the construction of the Hodge correlator twistor connection.
\subsubsection{Green functions for a family of compact Riemann surfaces}\label{section:Green_family}
To begin with, let us recall a family of Green functions considered by Goncharov in \cite[Section 7.1]{Gon19}, which is necessary to define the Hodge correlator twistor connection.

Let $p\colon X \rightarrow B$ be a proper holomorphic submersion with connected compact Riemann surface fibers. 
Let $s_0, s_1, \ldots, s_n \colon B \to X$ be holomorphic sections with pairwise disjoint images.
Set $S = \bigcup_{i=0}^n s_i(B)$ and $S^* = \bigcup_{i=1}^n s_i(B)$.
Then $S$ is a smooth divisor, and the points of $S \cap X_b$ are the marked points on $X_b$.
Fix a nowhere-vanishing section $v_0$ of $s_0^*T_{X/B}$.

Then, we have the graded  variations of real mixed Hodge structures over $B$ as follows.
Let $p^\circ: X \setminus S \to B$ be the restriction of $p$. Set
\begin{align}
&V^{\vee}_{X, S^{\ast}} \coloneqq \gr^W R^1 p_{\ast}^\circ \R_{X\setminus S} = H^1(X_{/B}; \R) \oplus \R[S^{\ast}_{/B}](-1)	\\
&V_{X, S^{\ast}} \coloneqq (V^{\vee}_{X, S^{\ast}})^{\vee} = H_1(X_{/B}; \R) \oplus \R[S^{\ast}_{/B}](1)	
\end{align}
where
\begin{align}
	&\R[S^{\ast}_{/B}](-1)\coloneqq \R[S^{\ast}_{/B}] \otimes \R(-1) \cong  \R[S^{\ast}_{/B}] \otimes H^2(X_{/B}; \R)\\
	&\R[S^{\ast}_{/B}](1)\coloneqq \R[S^{\ast}_{/B}] \otimes \R(1) \cong   \R[S^{\ast}_{/B}] \otimes H_2(X_{/B}; \R)
\end{align}
and $\R(n) \coloneqq (2 \pi i)^n \R$ denotes the $n$th Tate twist of weight $-2n$ with Hodge bidegree  $(-n,-n)$. 
The weight-one graded piece of $V^{\vee}_{X, S^{\ast}}$ is $R^1 p_{\ast}\R_{X}= H^1(X_{/B}; \R)$. 
The weight-two graded piece is the kernel of the sum map 
$\R[S_{/B}](-1) \to \R(-1)$ given by $\sum_i a_i[s_i] \to \sum_i a_i$.
Omitting the residue at $s_0$ identifies this kernel with $\R[S^{\ast}_{/B}](-1)$.
Thus, the only possible Hodge types of the complexified fibers of $V^{\vee}_{X, S^{\ast}}$ are $(1,0), (0,1)$, and $(1,1)$. 

Let $p\colon X \rightarrow B$ be a proper holomorphic submersion. Then, by Ehresmann's theorem, $p$ becomes a fiber bundle (cf.~\cite[Theorem C.10]{PeSt08}). 
The Gauss--Manin connection $\nabla_{GM}$ in $R^k p_{\ast} \C$ is described as follows. The associated holomorphic vector bundle has sheaf of sections $R^k p_{\ast} \C \otimes_\C \mathcal{O}_B$.
Let $\lambda $ be a smooth section of the associated smooth bundle. 
Represent $\lambda_b$ by a smooth family of closed $k$-forms $\alpha_b$ on the fibers and choose a $k$-form $\beta$ on $X$ restricting to $\alpha_b$ on each $X_b$. 
For $\xi \in T_bB$, let $\widetilde{\xi}$ be a lift along $X_b$. Then,
\[
(\nabla_{\mathrm{GM}}\lambda)_b(\xi) = [(\iota_{\widetilde{\xi}} d\beta)|_{X_b}] \in H^k(X_b;\C).
\]
Since $d\beta$ has zero restriction to each fiber, the restricted form in this formula is independent of the lift.
Its cohomology class is independent of the choice of representatives and extension.

Let $\mathcal{H}= H_1(X_{/B}; \R)= (R^1 p_* \R_X)^\vee$ be a local system over $B$ with Gauss--Manin connection $\nabla_{GM}$. Its fiber over $b \in B$ is $H_1(X_b; \R)$. 
The Gauss--Manin connection preserves the integral lattice local system $(R^1 p_* \Z_X)^\vee\subset \mathcal{H}$. 
The Albanese variety $\mathrm{Alb}(X_b)$ of $X_b$ is identified, as a real torus,  with
\begin{equation}
	\mathrm{Alb}(X_b) \cong H_1(X_b; \R)/ H_1(X_b; \Z).
\end{equation}
Translation identifies the tangent space of $\mathrm{Alb}(X_b)$ at any point with $H_1(X_b; \R)$.
Let $\pi \colon X \times_B X \rightarrow B$ be the structure map and $\pi^{\ast} \mathcal{H} \rightarrow X \times_B X$ be the pullback of $\mathcal{H} \rightarrow B$ along $\pi$. Then, there is a $\pi^{\ast} \mathcal{H}$-valued smooth  differential form over $X \times_B X$ 
\begin{equation}
	\nu \in \mathcal{A}^1_{X \times_B X} \otimes \pi^{\ast} \mathcal{H}
\end{equation}
defined as follows. 
Let $\Phi\colon X \times_B X \to \mathrm{Alb}(X_{/B})$ be the difference map, sending $(x_1, x_2)$ to the Albanese class of $x_1 - x_2$.
For $v \in T_{(x_1, x_2)}(X \times_B X)$, subtract from $d\Phi(v)$ the horizontal lift of $d \pi(v)$ at $\Phi(x_1, x_2)$.
This vertical tangent vector defines $\nu(v)$ via the identification of the vertical tangent space with $H_1(X_b; \R)$, where $b=\pi(x_1, x_2)$.

%%%%%%%%%%%%%%%%%%%%%%%%%%%%
Let $\mathcal{H}_{\C} \coloneqq \mathcal{H} \otimes \C = \mathcal{H}_{\C}^{-1,0} \oplus \mathcal{H}_{\C}^{0,-1}$ be the Hodge decomposition with a pairing $\langle- , - \rangle\colon\mathcal{H}_{\C}^{-1,0} \otimes \mathcal{H}_{\C}^{0,-1} \rightarrow \C$ induced by the intersection pairing $H_1(X_b; \Z)\wedge H_1(X_b; \Z) \rightarrow \Z(1)$.
By composing the wedge product and the intersection pairing $\langle - , - \rangle$, we obtain the canonical $(1,1)$-form
\begin{equation}
	\langle \nu\wedge \nu \rangle \in \mathcal{A}^{1,1}_{X \times_B X}.
\end{equation}
On each fiber $X_b\times X_b$, 
let $\langle\nu\wedge\nu\rangle^{[1\times1]}$ denote the component of degree one in each factor.
Let $\Delta \subset X \times_B X$ be the relative diagonal.
A section $a \colon B \rightarrow X$ determines a divisor $S_a =(a(B) \times_B X) \cup (X \times_B a(B))$ in $X \times_B X$.
Its fiber over $b \in B$ is $\{a(b)\} \times X \cup X \times \{a(b)\}$. 
Write $\delta_\Delta $ and $\delta_{S_a}$ for the delta currents on $X \times_B X$ supported on $\Delta$ and $S_a$.

Then a Green current for a  family of Riemann surfaces is defined as follows \cite[Definition 7.1]{Gon19}.
Let $p: X \rightarrow B$ be a  proper holomorphic submersion and $a\colon B \rightarrow X$ be a section of $p$. A \textit{Green current} $G_a(x,y)$ is a $0$-current on $X \times_B X$ satisfying the following differential equation:
\begin{equation}\label{eq:GC_family}
	\bar{\partial} \partial G_a(x,y) = \delta_{\Delta} - \delta_{S_a} - \langle \nu \wedge \nu \rangle^{[1\times 1]}.
\end{equation}

\begin{remark}
\begin{enumerate}
\item On each fiber $X_b\times X_b$, the right-hand side of the equation \eqref{eq:GC_family} represents the zero cohomology class, so the $\bar\partial\partial$-lemma gives a solution.
\item  The fiberwise equation determines $G_a$ up to addition of the pullback of a function $f$ on $B$
\cite[Section~7.1]{Gon19}.
\item A nowhere-vanishing section $v \in \Gamma(B, a^*T X_{/B})$ determines the  normalized Green function $G_v(x,y)$ by the tangent-vector normalization of \cite[Section~3.1]{Gon19}. Taking $a = s_0$ and $v=v_0$, we write $G_{v_0}(x,y)$ for this normalized Green function.
\end{enumerate}
\end{remark}
In what follows, taking a section $v_0$ of the fiber bundle $T_{s_0} X_{/B}$, we consider the Green function  $G_{v_0}(x,y)$ normalized by $v_0$.

Let $(z,w)$ be the coordinates on $\C^2$. We call $\C^2$ the \emph{twistor plane} and  $\C_{\twi} \coloneqq \{(z,w) \in \C^2 \mid z+w=1 \in \C\} \subset \C^2$ the \emph{twistor line}. 
We parametrize $\C_{\twi}$ by $(z,w)=(1-u, u)$ via the coordinate  $u \in \C$. The twistor plane $\C^2$ is equipped with an antiholomorphic involution  $\sigma: \C^2 \rightarrow \C^2$ defined by $\sigma((z,w)) = (\bar{w}, \bar{z})$. 
The antiholomorphic involution $\sigma$ preserves the twistor line $\C_{\twi}$.
Then, Goncharov's twistor version of $d^{\C} G_{a}$ is defined as follows.
Let $p\colon X \rightarrow B$ be a proper map,  $a\colon  B \rightarrow X$ be a section of $p$, and  $G_a(x,y)$ be the Green current on $X \times_B X$. Pull $G_a$ back to $(X \times_B X) \times \C^2$, and use the same notation for the pullback. Let $\mathsf{D}^{\C}$ be the twistor version of $d^{\C}$ defined by
    \begin{equation}
        \mathsf{D}^{\C} = (w \partial - z \bar{\partial}) + (z dw - w dz)
    \end{equation}
    for $(z,w) \in \C^2$. We consider the current 
    \begin{equation}
        \mathsf{D}^{\C} G_a(x,y)\coloneqq ((w \partial - z \bar{\partial}) + (z dw - w dz))G_a(x,y) \in \mathcal{D}'^{\ast, \ast}(X\times_{B} X) \otimes \Omega_{\C^2}^{\bullet}
    \end{equation}
     where $\Omega_{\C^2}^{\bullet}$ denotes the space of algebraic differential forms on $\C^2$ and $\mathcal{D}'^{\ast, \ast}$ denotes the space of currents bigraded by Dolbeault type.
Note that $\mathsf{D}^{\C}$ restricts to
\begin{equation}
	\mathsf{D}^{\C}|_{ \C_{\twi}} = u \partial - (1-u) \bar{\partial} + du
\end{equation}
on the twistor line $(1-u, u) \in \C_{\twi} \subset \C^2$.
On the twistor line we therefore obtain
    \begin{equation}
(\mathbf{d} + d_{\C_{\twi}}) \mathsf{D}^{\C} G_a =\bar{\partial} \partial G_a(x,y) = \delta_{\Delta} - \delta_{S_a} - \langle \nu \wedge \nu \rangle^{[1\times 1]}.
\end{equation}
The current $\mathsf{D}^{\C} G_a$ is real in the following sense. Let $c$ denote complex conjugation on the entire tensor product of currents on $X\times_B X$ with algebraic differential forms on the twistor plane. Then,
\begin{equation}\label{eq:reality_prop}
    (c \circ \sigma)^{\ast} \mathsf{D}^{\C} G_a = \mathsf{D}^{\C} G_a
\end{equation}
since $(c \circ \sigma)^{\ast} \mathsf{D}^{\C} = - \mathsf{D}^{\C}$ and $(c \circ \sigma)^{\ast} G_a= - G_a$.
Recall that the group $\C^{\times} \times \C^{\times}$ acts on the twistor plane $\C^2$ by 
\begin{equation}
    (\C^{\times} \times \C^{\times}) \times \C^2 \rightarrow \C^2;\quad ((\lambda, \mu), (z,w)) \mapsto (\lambda z, \mu w)
\end{equation}
and on $\mathcal{D}'^{\ast, \ast}(X\times_{B} X)$ by
\begin{equation}
    (\C^{\times} \times \C^{\times}) \times \mathcal{D}'^{s, t}(X\times_{B} X)\rightarrow  \mathcal{D}'^{s, t}(X\times_{B} X);\quad ((\lambda, \mu), \alpha_{s,t}) \mapsto (\lambda^s \mu^t  \alpha_{s,t}).
\end{equation}
Under the induced action on algebraic differential forms, $dz$ and $dw$ have the same weights as $z$ and $w$, respectively. Thus, both $\mathsf{D}^{\C}$ and $\mathsf{D}^{\C} G_a$ have Hodge bidegree $(1,1)$.

\subsubsection{Hodge correlator twistor connection} \label{subsection:hdoge_corr_twist_conn}
We recall the definition of the Hodge correlator twistor connection following \cite[Section~7.2]{Gon19}.
We set 
\begin{equation}
    V_{X, S^{\ast}}^{\vee} \coloneqq  H^1(X_{/B}; \R) \oplus \R[S^{\ast}_{/B}](-1) \cong H^1(X_{/B}; \R) \oplus \R[S^{\ast}_{/B}]\otimes H^2(X_{/B}; \R)
\end{equation}
and denote by $G_{s_0}(x,y)$ the normalized Green current associated with the section $s_0\colon B \rightarrow X$ and a nowhere-vanishing  section of $s^*_0TX_{/B}$. To emphasize the distinguished section $s_0$, we suppress the chosen section of tangent vectors $v$ in this notation.

We first define the Hodge correlator map $\CorH$. Let $T$ be a plane tree, not necessarily trivalent, with an orientation $\Or_T$. We assume that $T$ does not have bivalent vertices. A decoration $\dec$ assigns a label to each external vertex of $T$. Reading the labels in clockwise order determines a cyclic word $W$. We write $\hat{\kappa}(T,\dec;\Or_T)$ for the current associated with this decoration. The sum over decorations compatible with $W$ is introduced in Section~\ref{sec:HCC}.

We define the Hodge correlator map $\CorH$ for $(T,\dec; \Or_T)$ in two cases: (I)  $T$ has more than one edge, and (II) $T$ is a tree with a single edge $E$.

\noindent
Case (I). Suppose $T$ has more than one edge. In other words, $T$ has at least one internal vertex. Let $X_T^{\mathrm{int}}$ be the fiber product over $B$ of the copies of $X$ indexed by the internal vertices of $T$.
Write $x_v$ for the coordinate in the factor indexed by an internal vertex $v$.
Then, we define a current $\hat{\kappa}(T, \dec; \Or_T)$ on $X_T^{\mathrm{int}} \times \C^2$ associated with $(T, \dec; \Or_T)$ as follows. 
We use complex coefficients for the decorations. 
Each external vertex of $T$ is decorated either by a generator $\{s_i\}\in\C[S^*_{/B}]$ or by a local section $\omega$ of  $H^1(X_{/B}; \C)$. 
For each cohomology label $\omega$, choose a smooth complex-valued one-form $\alpha$ on $X$ whose restriction to each fiber $X_b$ is the harmonic representative of $\omega_b$.
Note that the set of external edges of $T$ is decomposed into the set of \emph{$S^{\ast}$-decorated edges} whose external vertices are $S^{\ast}$-decorated and that of \emph{special edges} whose external vertices are decorated by $H^1(X_{/B})$.
Then, for an edge $E$ of $T$, according to whether $E$ is an internal edge, $S^{\ast}$-decorated edge, or special edge, we define a current on $X_T^{\mathrm{int}} \times \C^2$ as follows:
\begin{itemize}
	\item If $E = (v_i,v_j)$ is an internal edge, then we set $\mathsf{D}^{\C} G_{E} = \mathsf{D}^{\C} G(x_i,x_j)$.
	\item If $E = (v_i, v_j)$ is an external edge with an external vertex $v_i$ decorated by a section $s \in S^{\ast}$, we set $\mathsf{D}^{\C} G_{E}=  \mathsf{D}^{\C} G(s,x_j)$.
	\item If $E=(v_i,v')$ is an external edge whose external vertex $v'$
is decorated by a section $\omega$ of $H^1_{dR}(X_{/B})$, set $\alpha_E=p_{v_i}^*\alpha$,
where $p_{v_i}$ is the projection onto the copy of $X$
indexed by $v_i$.
\end{itemize}
Label the internal and $S^*$-decorated edges by  $E_0, \ldots, E_r$, and the special edges by  $F_1, \ldots, F_k$. We assume that the order $F_1, \ldots, F_k$  is compatible with the cyclic order induced from that of the plane containing the tree $T$. This order of the set of edges determines an element of the orientation torsor of the tree $T$:
\begin{equation}
	(E_0 \wedge \cdots \wedge E_r) \wedge (F_1 \wedge \cdots \wedge F_k) \in \mathrm{or}_{T}.
\end{equation}
Here, an empty wedge product is interpreted as $1$.
Then, we define $\hat{\kappa}_T$ by
\begin{equation}\label{eq:def_kappa}
	\hat{\kappa}(T, \dec; \Or_T) \coloneqq   \operatorname{sgn}_{\Or_T}(E_0 \wedge \cdots \wedge E_r \wedge F_1 \wedge \cdots \wedge F_k) \cdot \mathsf{D}^{\C} G_{E_0} \wedge \cdots \wedge \mathsf{D}^{\C} G_{E_r} \wedge \alpha_{F_1} \wedge \cdots \wedge \alpha_{F_k}
 \end{equation}
where $\operatorname{sgn}_{\Or_T}(E_0 \wedge \cdots \wedge E_r \wedge F_1 \wedge \cdots \wedge F_k)$ is the sign comparing the displayed ordering with  $\Or_{T}$, i.e.,
\[
\operatorname{sgn}_{\Or_T}(E_0 \wedge \cdots \wedge E_r \wedge F_1 \wedge \cdots \wedge F_k) \coloneqq (E_0 \wedge \cdots \wedge E_r \wedge F_1 \wedge \cdots \wedge F_k) / \mathrm{Or}_{T}.
\]
The signed wedge product $\hat{\kappa}(T, \dec; \Or_T)$ is independent of the chosen numbering of the edges.
Then, as Goncharov showed in \cite[Theorem~7.3]{Gon19}, the current $\hat{\kappa}(T, \dec; \Or_T)$ is a current on $X_T^{\mathrm{int}} \times \C^2$ and algebraic along the twistor plane, that is, 
\[
\hat{\kappa}(T, \dec; \Or_T) \in \mathcal{D}'^{\ast,\ast}(X_T^{\mathrm{int}}) \otimes_\C \Omega^{\leq 1}_{\C^2}
\]
where $ \mathcal{D}'^{\ast,\ast}(X_T^{\mathrm{int}})$ and $\Omega_{\C^2}^{\leq 1}$ denote the Dolbeault complex of currents on $X_T^{\mathrm{int}}$ and 
the space of 
algebraic differential forms of degrees $0$ and $1$. Since every twistor $1$-form component of an edge factor is proportional to $z dw-wdz$,  $\hat{\kappa}$ has twistor degree at most one.
Integrating the current $\hat{\kappa}(T, \dec; \Or_T)$ along the fibers of $p_T$
\[
p_T \colon X_T^{\mathrm{int}} \times \C^2  \to B \times \C^2
\]
gives the Hodge correlator map $\CorH$ for $(T, \dec;\Or_T)$ as follows:
\[
\CorH(T,\dec;\Or_T)
\coloneqq (p_T)_*\hat{\kappa}(T,\dec;\Or_T)
 \in \mathcal{D}'^{\ast,\ast}(B) \otimes_\C \Omega^{\leq 1}_{\C^2}.
\]
Note that in this expression, the chosen section $v_0$ of the fibration $T_{s_0} X_{/B}$ is suppressed. 
If $T$ has $I$ internal vertices, fiber integration lowers the total degree by $2I$. Since each edge contributes a factor of total degree one, the resulting current has total degree $|E(T)|-2I$, where $|E(T)|$ denotes the number of edges of $T$.
In particular, this degree is one when $T$ is trivalent.

\noindent
Case (II). Suppose $T$ consists of a single edge $E$. In this case, $T$ has no internal vertex and so the Hodge correlator map is defined without integration. There are three possible types of decoration.

\noindent
Case (II-1): $T = T_1$ is decorated by two distinct sections $s,t \in S^{\ast}$. These sections define a map $(s,t): B \rightarrow X \times_B X$. Then, we set
\begin{equation}\label{eq:modified_II_1}
	\CorH(T_1)(\{s\}\otimes \{t\}) \coloneqq  \mathsf{D}^{\C}_B ((s,t)^* G_{v_0}) \in \mathcal{D}_B^{'\ast, \ast} \otimes \Omega_{\C^2}^{\leq 1}.
\end{equation}
Here $ \mathsf{D}^{\C}_B = (w \partial_B - z \bar{\partial}_B) + (z dw - w dz)$. 
For two identical labels, we set $\CorH(T_1)(\{s\}\otimes \{s\})=0$ by convention.

\noindent
Case (II-2): Let $T_2$ be a single-edge tree with one external vertex labelled by a marked section $s\in S^*$ and the other by a cohomology section represented by a smooth $1$-form $\alpha$ on $X$, chosen as in Case (I). We set
\begin{equation}
	\CorH(T_2)(\{s\}\otimes \alpha) \coloneqq  s^{\ast}(\alpha) \in \mathcal{A}^1_B.
\end{equation}

\noindent
Case (II-3): Let $T_3$ be a single-edge tree whose two external vertices are labelled by cohomology sections represented by $\alpha$ and $\beta$, respectively. We set $\CorH(T_3)(\alpha \otimes \beta)=0$.

\begin{remark}
    For a single edge with distinct marked endpoints, Goncharov uses $G(s,t)$ as a degree-zero current representing a Green datum in the Hodge complex. 
    Equation \eqref{eq:modified_II_1} gives the twistor transform of the datum.
\end{remark}

\subsubsection{The Hodge correlator class}\label{sec:HCC}
Next, we define the Hodge correlator class which is the connection form of the Hodge correlator twistor connection.

Choose a local basis $\{\gamma_i\}$ of $ V_{X,S^*}^{\vee}$ and let $\{h_{\gamma_i}\}$ be the dual basis in $V_{X,S^*}$. Set
\[
\gamma \mid h \coloneqq \sum_k \gamma_k \mid h_{\gamma_k} = \sum_k \gamma_k \otimes h_{\gamma_k} \in V_{X,S^*}^{\vee} \otimes V_{X,S^*}
\]
the Casimir element that represents the identity map on $V_{X,S^*}^{\vee}$. Then, the Hodge correlator class $\mathbf{G}$ is defined as the sum 
\[
\mathbf{G} \coloneqq \sum_{m\geq 2} \sum_T \sum_W \frac{1}{|\Aut(W)|} \CorH(T, \Or_T)((\gamma_1 \mid h_{\gamma_1} \otimes \gamma_2 \mid h_{\gamma_2} \otimes \cdots \otimes \gamma_m \mid h_{\gamma_m})_{\calC}) \otimes \R(-1).
\]
For each $m\ge 2$, let $\mathcal{T}_m$ be the set of isomorphism classes of plane trivalent trees with $m$ external vertices numbered $1,\ldots,m$ in clockwise order. Isomorphisms preserve the numbering. 
The sum over $T$ runs over $\mathcal{T}_m$, and the sum over $W$ runs over the cyclic-word basis of degree $m$. 
For each $W$, choose a representative $\gamma_1\otimes\cdots\otimes\gamma_m$. 
For $T\in\mathcal {T}_m$, let $\operatorname{dec}_{T,W}$ be the decoration assigning $\gamma_j$ to the external vertex numbered $j$.
Writing $h_{\gamma_j}$ for the dual basis element corresponding to $\gamma_j$, we set
\[
\begin{aligned}
&\operatorname{Cor}_{\mathcal H}(T;\mathrm{Or}_T)
\bigl(
((\gamma_1\mid h_{\gamma_1})\otimes\cdots\otimes
  (\gamma_m\mid h_{\gamma_m}))_\calC
\bigr) \coloneqq
\operatorname{Cor}_{\mathcal H}
(T,\operatorname{dec}_{T,W};\mathrm{Or}_T)
\cdot (h_{\gamma_1}\otimes\cdots\otimes h_{\gamma_m})_\calC .
\end{aligned}
\]
\begin{remark}
    In \cite[Section~7.2]{Gon19}, cyclic shifts are described in terms of the labels. 
    Here we fix a representative of each cyclic word and sum over the trees in $\mathcal T_m$, whose external vertices are numbered in clockwise order. Cyclically shifting the representative amounts to cyclically renumbering the external vertices, which permutes the terms of the sum.
\end{remark}
The Hodge correlator class $\mathbf{G}$ is explicitly expressed as
\[
\mathbf{G} = 	\mathbf{G}_{0,0} + \sum_{s,t \geq 0} z^s w^t ((z dw - wdz) \wedge (s + t +1) \mathbf{G}_{s+1, t+1}  + ( w \partial' - z \partial'') \mathbf{G}_{s+1, t+1})
\]
where $\mathbf{d} = \partial' + \partial''$ is the decomposition into components of Hodge bidegrees $(1,0)$ and $(0,1)$.
Let $\pi\colon B \times \C^2 \to B$ be the canonical projection and let $\CLie_{X,S^{\ast}}$ denote the Lie algebra local system obtained from the construction \eqref{eq:CLie} by taking $\rT(V_{X,S^*})$ as $A_{H,S^*}$. Then, it turns out that the Hodge correlator class $\mathbf{G}$ is a $\pi^*(\CLie_{X,S^{\ast}}(-1))$-valued current on $B \times \C^2$ \cite[Lemma~7.7]{Gon19}. Thus, it gives rise to a connection on $B \times \C^2$ with values in the Lie algebra $\pi^*(\CLie_{X,S^{\ast}}(-1))$ in the category of variations of real Hodge structures which is  called 
the \emph{Hodge correlator twistor connection} and denoted by $\nabla_{\mathbf{G}}$:
\[
\nabla_{\mathbf{G}} \coloneqq \mathbf{d} + d_{\C^2} + \mathbf{G}.
\]
The connection enjoys the following  properties.
\begin{theorem}{(\cite[Theorem~7.8]{Gon19})}
    The connection $\nabla_{\mathbf{G}}$ satisfies the following properties.
\begin{itemize}
    \item The connection $\nabla_{\mathbf{G}}$ is a $\C^* \times \C^*$-equivariant connection on $B \times \C^2$.
    \item The restriction of the connection $\nabla_{\mathbf{G}}$ to $B \times \C_{\twi}$ is flat. That is, the Maurer--Cartan equation
    \[
    (\mathbf{d} + d_{\C_{\twi}})\mathbf{G}' + \mathbf{G}' \wedge \mathbf{G}' =0
    \]
    holds. Here, we set $\mathbf{G}'  \coloneqq \mathbf{G}|_{B \times \C_{\twi}}$.
\end{itemize}

\end{theorem}

\subsection{The Lie algebra of special derivations}
Let $H$ be a finite-dimensional vector space with a symplectic structure $\omega^{\vee} \in \Lambda^2 H^{\vee}$. 
Let $\{p_i, q_i\}$ be a symplectic basis in $H$ such that $\omega^{\vee}(p_i, q_j) = \delta_{ij}, \omega^{\vee}(p_i, p_j) = \omega^{\vee}(q_i, q_j)=0$.
Let $\omega = \sum_i p_i \wedge q_i \in \Lambda^2 H$ be a dual of $\omega^{\vee}$.

Let $S$ be a finite set. We denote by $A_{H,S} = \rT(H \oplus \Q[S])$ the tensor algebra generated by $H$ and $\Q[S]$ and by $L_{H,S} = \mathbb{L}(H \oplus \Q[S])$ the free Lie algebra generated by $H$ and $\Q[S]$.
Note that $A_{H,S}$ is the universal enveloping algebra of $L_{H,S}$, i.e., $A_{H,S} = U(L_{H,S})$.
Let $X_s$ denote the generator corresponding to $s \in S$.
The dual $\omega$ of the symplectic structure $\omega^{\vee}$ provides an element $[p,q] \coloneqq \sum_{i} [p_i, q_i] \in A_{H,S}$.
We denote by $\bar{A}_{H,S}$ the quotient of $A_{H,S}$ by the two-sided ideal generated by $[p,q] + \sum_{s \in S}X_s$. 
Similarly, we denote by $\overline{L}_{H,S}$ the quotient of $L_{H,S}$ by the ideal generated by $[p,q] + \sum_{s \in S}X_s$. When $S = \emptyset$, we set $A_H \coloneqq A_{H,\emptyset}, L_H \coloneqq L_{H, \emptyset}$ and so on.

We now assume that $S \neq \emptyset$ and $a \in S$. Set $S_a^* \coloneqq S -\{a\}$. Then, there are canonical isomorphisms
\begin{equation}\label{eq:isom}
A_{H, S_a^*} \overset{\cong}{\longrightarrow}\bar{A}_{H,S}, \quad L_{H, S_a^*} \overset{\cong}{\longrightarrow}\overline{L}_{H,S}
\end{equation}
since one can express $X_a$ as $X_a = - \sum_{s \in S_a^*} X_s - [p,q]$.
In particular, when $a = 0 \in S$, we set $S^* \coloneqq S_0^*$. 
Under the isomorphism \eqref{eq:isom}, a special derivation of the algebra $\bar{A}_{H,S} = A_{H,S^*_a}$ is defined as follows. 
A derivation $\mathcal{D}$ of the algebra $\bar{A}_{H,S} \overset{\eqref{eq:isom}}{=} A_{H,S^*_a}$ is \emph{special} if for each $s \in S_a^*$ there exists $B_s \in A_{H,S_a^*}$ such that 
\[
\mathcal{D}(X_a) = 0, \quad \mathcal{D}(X_s) = [B_s, X_s]\quad (s \in S_a^*)
\]
holds. Special derivations form a Lie algebra and we denote it by $\Der^S(A_{H,S_a^*})$. 

Let $A$ be the free associative algebra on a finite set $\mathcal{S}$ equipped with its standard augmentation map.
Then, there are linear maps
\[
\partial / \partial X_s \colon \calC(A) \to A; \quad (X_{s_1} X_{s_2} \cdots X_{s_k})_\calC \mapsto \sum_{s_i = s} X_{s_{i+1}} X_{s_{i+2}} \cdots X_{s_{i-1}}
\]
where the sum is taken over all $i$ such that $s_i=s$, and the indices $(i+1,\ldots,i-1)$ are taken modulo $k$.
It turns out that the following relation holds: For any cyclic word $F \in \calC(A)$
\begin{equation}\label{eq:boundary_rel}
\sum_{s \in \mathcal{S}}\left[\frac{\partial F}{ \partial X_s}, X_s \right] = 0.
\end{equation}
As in \cite[Lemma~8.2]{Gon19}, there is a map
\[
\kappa_a \colon \calC(A_{H,S_a^*}) \to \Der^S(A_{H,S_a^*})
\]
defined as follows. For a cyclic word $F \in \calC(A_{H,S_a^*})$, the derivation $\kappa_a(F)$ acts on the generators by
\[
X_a \mapsto 0,\quad p_i \mapsto - \frac{\partial F}{\partial q_i},\quad q_i \mapsto \frac{\partial F}{\partial p_i}, \quad X_s \mapsto \left[X_s, \frac{\partial F}{\partial X_s}\right]\quad (s \in S_a^*).
\]
Note that this definition depends on the isomorphism \eqref{eq:isom}. When $a=0$, we set $\kappa \coloneqq \kappa_0$ as the original setting in \cite[Lemma~8.2]{Gon19}.
Next, we define $\CLie_{H,S_a^*}$ and its Lie bracket. 
Set
\begin{equation}\label{eq:CLie}
\CLie^{\vee}_{H,S_a^*} = \frac{\calC(A_{H,S_a^*}^{\vee})}{\text{shuffle relation}}, \quad \CLie_{H,S_a^*} = \text{the dual of $\CLie^{\vee}_{H,S_a^*}$}.
\end{equation}
Here, the subspace of shuffle relations in $\calC(A^{\vee}_{H,S^*_a})$ is defined as the subspace generated by the elements
\[
\sum_{\sigma \in \Sigma_{p,q}} (v_0 \otimes v_{\sigma(1)} \otimes \cdots \otimes v_{\sigma(p+q)})_\calC\quad (p,q \geq 1)
\]
where the sum is over all $(p,q)$-shuffles.
Then, the map $\kappa_a$ restricts to a Lie algebra homomorphism
\[
\kappa_a \colon \CLie_{H,S_a^*} \to \Der^S L_{H,S_a^*}
\]
where the Lie bracket on $\CLie_{H,S_a^*}$ is induced from that on $\calC(A_{H,S_a^*})$ given by
\begin{equation}\label{eq:bracket}
\{F,G\} = \left( \sum_{s \in S_a^*} \left[\frac{\partial F}{\partial X_s}, \frac{\partial G}{\partial X_s} \right]\cdot X_s + \sum_{i} \left( \frac{\partial F}{\partial p_i} \cdot \frac{\partial G}{\partial q_i}- \frac{\partial F}{\partial q_i} \cdot \frac{\partial G}{\partial p_i}\right) \right)_\calC\quad (F, G \in \calC(A_{H,S_a^*})).
\end{equation}
\begin{remark}
    In Goncharov’s formulation \cite[Proposition~8.3(i)]{Gon19}, the definition of $\{F,G\}$ contains a factor of $2$ in front of the sum over $s \in S^*$. We do not include this factor in our definition, since Goncharov’s formula in its stated form does not make $\kappa$ a Lie algebra homomorphism, while ours does. In any case, this difference in the formulas does not affect our main results.
\end{remark}
\subsection{The Jacobi form $F_{\tau}(\xi,\eta)$ and the Eisenstein--Kronecker--Lerch series $K_1(\xi,\eta,1)$}\label{sec:jacobi}
Let $\tau$ be an element in the upper half-plane $\mathfrak{h}\coloneqq \{ z \in \C \mid \Im(z) >0\}$. 
We recall the definition of the Jacobi form $F_{\tau}(\xi,\eta)$, which is also called the Kronecker theta function. Following Hain's note \cite{Hai20}, we denote by $F_{\tau}(\xi,\eta)$ the function used by Levin--Racinet \cite{LeRa07} and by $F_{\tau}^{\Zag}(u,v)$ the one used by Zagier \cite{Zag91}. The latter is a meromorphic function on $\C \times \C$ defined by
\[
F_{\tau}^{\Zag}(u,v) \coloneqq \frac{\theta_{\tau}'(0)\theta_{\tau}(u+v)}{\theta_{\tau}(u) \theta_{\tau}(v)}
\]
where $u, v \in \C$ and 
\[
\theta_{\tau}(u) \coloneqq \sum_{n \in \Z} (-1)^n q^{\frac{1}{2}(n+ \frac{1}{2})^2} e^{(n + \frac{1}{2})u},\quad q = e(\tau) \coloneqq  e^{2\pi i\tau}
\]
and $\theta_{\tau}'(u)$ is the differential of $\theta_{\tau}(u)$ with respect to $u$. The former is related to $F_{\tau}^{\Zag}(u,v)$ as follows:
\[
F_{\tau}(\xi, \eta) = 2\pi i F_{\tau}^\Zag(2\pi i \xi, 2\pi i \eta)
\]
The following is a list of the properties of $F_{\tau}(\xi, \eta)$ we use in this paper. For further details, see \cite[Section~3]{Zag91}, \cite[Section~8]{Hai20}, and \cite[Section~2.1]{Mat16}.
\begin{theorem}\label{thm:properties_jacobi}
    The Jacobi form $F_{\tau}(\xi,\eta)$ satisfies the following properties:
\begin{enumerate}
        \item (symmetry and parity) $F_{\tau}(\xi,\eta) = F_{\tau}(\eta,\xi) = - F_{\tau}(-\xi,-\eta)$
        \item (quasi-periodicity)
        \[
    F_{\tau}(\xi + m\tau + n, \eta) = \exp\left(-2\pi i m \eta\right) F_{\tau}(\xi, \eta)
    \]
    \item For any $m,n \in \Z$, the function $F_{\tau}(\xi, \eta)$ has a simple pole at $\xi = m + n \tau$ with residue $e^{-2\pi i n \eta}$, 
    a simple pole at $\eta=m + n \tau$ with residue $e^{-2\pi i n\xi}$, 
    and is holomorphic for $\xi, \eta \notin \Gamma=\Z \oplus \Z\tau$.
    \end{enumerate}
\end{theorem}

Next, we recall the definition of the Eisenstein--Kronecker--Lerch series following \cite[Definition~1.1]{BK10} (see also \cite[VIII,\S12]{Wei76}). Let $\Gamma$ be the  lattice $\Z \oplus \Z\tau$ and let $a \geq 0$ be an integer. Let $\xi \in \C \setminus \Gamma$, and $\eta \in \C$. The Eisenstein--Kronecker--Lerch series $K_a(\xi,\eta,s; \Gamma)$ is defined by
\[
K_a(\xi,\eta, s; \Gamma) = \sum_{\gamma \in \Gamma} \frac{\chi_{-\eta}(\gamma)(\bar{\xi} + \bar{\gamma})^a}{|\xi + \gamma|^{2s}}\quad \left(\Re(s) > \frac{a}{2} + 1\right)
\]
where, for any $z \in \C$, $\chi_z$ is the character of $\Gamma$ given by
\[
\chi_z(\gamma)
=\exp\left(
  \frac{2\pi i(z\bar{\gamma}-\bar{z}\gamma)}
       {\tau-\bar\tau}
\right).
\]
The series converges absolutely for $\Re(s) > a/2 + 1$. We write $K_a(\xi, \eta, s)$ instead of $K_a(\xi, \eta, s; \Gamma)$ if there is no fear of confusion. 
By \cite[Remark~1.2 and Proposition~1.3]{BK10}, $K_a(\xi,\eta,s)$ extends meromorphically to all $s\in\C$. In particular, when  $\xi, \eta \notin\Gamma$, it has no poles, i.e., it is an entire function of $s \in \C$. 
\begin{remark}
    In the notation of \cite{BK10},
$\chi_{-\eta}(\gamma)$ corresponds to  $\langle \gamma, \eta\rangle_\Gamma$.
\end{remark}
\begin{remark}
     For the distributional Fourier expansion of the analytically continued Eisenstein--Kronecker--Lerch series, see \cite[VIII, \S 17, (40)]{Wei76}.
Throughout this article, we interpret such Fourier series as distributions
and differentiate them in the distributional sense.
\end{remark}

To relate $F_{\tau}(\xi, \eta)$ and $K_1(\xi, \eta, 1)$, we recall the \emph{Kronecker theta function} $\Theta(\xi, \eta)$ for $\Gamma$ that is  defined by
\[
\Theta(\xi,\eta) = \frac{\theta^{\red}(\xi+\eta)}{\theta^{\red}(\xi) \theta^{\red}(\eta)} 
\]
where $\theta^{\red}(\xi)$ is a reduced theta function that satisfies the transformation formula \cite[(8)]{BK10}:
    \begin{equation}\label{eq:reduced}
    \theta^\red(\xi + \gamma) = \alpha(\gamma) \exp\left(\frac{2\pi i \xi \bar{\gamma}}{\tau -\bar{\tau}}  \right) \exp\left(\frac{\pi i|\gamma|^2}{\tau - \bar{\tau}} \right) \theta^\red(\xi)
    \end{equation}
    where $\alpha(\gamma) = 1$ for $\gamma \in 2 \Gamma$, $-1$ otherwise.
The function $\theta^{\red}(\xi)$ is holomorphic on $\C$,  has simple zeros at the points in $\Gamma$, and satisfies $(\theta^{\red})'(0)=1$.
For details, see \cite[Example~1.9]{BK10}.

\begin{theorem}{(\cite[VIII, \S 4, (7)]{Wei76}, \cite[Theorem~1.13]{BK10})}\label{thm:BK1.13}
    The Kronecker theta function $\Theta(\xi, \eta)$ and the Eisenstein--Kronecker--Lerch series $K_1(\xi,\eta,1)$ are related as follows.
    \[
\Theta(\xi,\eta) = \frac{\theta^{\red}(\xi+\eta)}{\theta^{\red}(\xi) \theta^{\red}(\eta)} = \exp\left( \frac{2\pi i \xi\bar{\eta}}{\tau - \bar{\tau}}\right) K_1(\xi,\eta,1)
\]
\end{theorem}

\begin{lemma}{(\cite[(12)]{BK10})}\label{lem:BK_eq12}
    The Kronecker theta function $\Theta(\xi, \eta)$ and the Jacobi form $ F_\tau(\xi,\eta)$ are related as follows.
    \[
    \Theta(\xi,\eta) = \exp\left(\frac{2\pi i \xi\eta}{\tau - \bar{\tau}} \right) F_\tau(\xi,\eta) = 2\pi i  \exp\left(\frac{2\pi i \xi\eta}{\tau - \bar{\tau}} \right) F_{\tau}^{\Zag}(2\pi i \xi, 2\pi i\eta)
    \]
\end{lemma}
\begin{proof}
    Since the assertion is stated without proof in \cite{BK10}, we give a sketch of the proof for the convenience of the reader. The transformation formula \eqref{eq:reduced} of the reduced theta function $\theta^\red(\xi)$ implies that,  for $\gamma_1, \gamma_2 \in \Z \oplus \Z \tau$, the Kronecker theta function $\Theta(\xi, \eta)$ transforms as
    \[
    \Theta(\xi + \gamma_1, \eta + \gamma_2) = \exp\left( \frac{2\pi i \gamma_1 \bar{\gamma_2}}{\tau - \bar{\tau}}\right) \exp\left( \frac{2\pi i (\xi \bar{\gamma_2} + \eta \bar{\gamma_1})}{\tau - \bar{\tau}}\right) \Theta(\xi, \eta).
    \]
    On the other hand, by the elliptic property (Theorem~\ref{thm:properties_jacobi}(ii)) of $F_{\tau}(\xi, \eta)$, one obtains
    \begin{align*}
    &\exp\left(\frac{2\pi i (\xi+\gamma_1)(\eta + \gamma_2)}{\tau - \bar{\tau}} \right)F_{\tau}(\xi+\gamma_1, \eta+\gamma_2) \\
    &= \exp\left( \frac{2\pi i \gamma_1 \bar{\gamma_2}}{\tau - \bar{\tau}}\right) \exp\left( \frac{2\pi i (\xi \bar{\gamma_2} + \eta \bar{\gamma_1})}{\tau - \bar{\tau}}\right)\cdot  \exp\left(\frac{2\pi i \xi\eta}{\tau - \bar{\tau}} \right) F_\tau(\xi,\eta)
    \end{align*}
    and so $ \Theta(\xi, \eta)$ and $\exp\left(\frac{2\pi i \xi\eta}{\tau - \bar{\tau}} \right) F_\tau(\xi,\eta)$ satisfy the same transformation formula. Moreover, their residues at $\xi=0$ are equal to $1$. By symmetry, the residues also agree along $\eta = 0$.
    The common transformation law then gives agreement along all
lattice translates of these two divisors.
Therefore, the functions $\Theta(\xi,\eta)$ and $ \exp\left(\frac{2\pi i \xi\eta}{\tau - \bar{\tau}} \right) F_\tau(\xi,\eta)$ are both meromorphic functions on $\C \times \C$ with the same simple poles with the same residues. Thus, the difference
    \[
     \Theta(\xi,\eta) - \exp\left(\frac{2\pi i \xi\eta}{\tau - \bar{\tau}} \right) F_\tau(\xi,\eta)
    \]
    is a holomorphic function on $\C \times \C$ and is identically equal to zero by \cite[Lemma~1.11]{BK10}.
\end{proof}

As a consequence of Theorem~\ref{thm:BK1.13} and Lemma~\ref{lem:BK_eq12}, we obtain the following explicit relation between the Jacobi form $F_{\tau}(\xi,\eta)$ and the Eisenstein--Kronecker--Lerch series $K_1(\xi,\eta,1)$. 
\begin{lemma}\label{lem:Jacobi_eisen}
The following identity holds.
    \[
    F_{\tau}(\xi,\eta) = \exp\left(\frac{2\pi i \xi(\bar{\eta}-\eta)}{\tau - \bar{\tau}} \right) K_1(\xi,\eta,1)
    \]
\end{lemma}

\subsection{The elliptic KZB connection}\label{sec:elliptic_kzb}
We recall the elliptic Knizhnik--Zamolodchikov--Bernard one-form, or
elliptic KZB one-form for short following \cite{Hai20} and \cite{Mat16}. For details, see the references cited therein.

We first fix some notation for free Lie algebras. Let $\mathbb{L}_{\C}(x_0, x_1)$ be the degree completion of the free Lie algebra generated by $x_0$ and $x_1$ over $\C$. The ring $\C\langle \langle x_0, x_1 \rangle \rangle$ of noncommutative formal power series in two variables $x_0, x_1$ is the completed universal enveloping algebra of $\mathbb{L}_{\C}(x_0, x_1)$ and gives rise to the following representation
\[
\C\langle \langle x_0, x_1 \rangle \rangle \to \End_\C(\mathbb{L}_{\C}(x_0, x_1)); \quad f(x_0, x_1) \mapsto f(\ad(x_0), \ad(x_1))
\]
where $\ad \colon \mathbb{L}_{\C}(x_0, x_1) \to \mathrm{Der}(\mathbb{L}_{\C}(x_0, x_1)) \subset \End_{\C} (\mathbb{L}_{\C}(x_0, x_1))$ is the adjoint representation. We denote the action of $f(x_0, x_1)$ on $\psi=\psi(x_0, x_1) \in \mathbb{L}_{\C}(x_0, x_1)$ by $f(x_0, x_1) \cdot \psi = f(\ad(x_0), \ad(x_1))(\psi)$. Note that $\ad$ is an injective Lie algebra homomorphism since $\mathbb{L}_{\C}(x_0, x_1)$ has trivial center.

The elliptic KZB one-form $\omega_{\KZB}$ is the formal $\mathbb{L}_\C(x_0, x_1)$-valued differential one-form on $\C - \Gamma$ defined by
\[
\omega_{\KZB} = x_0 F_{\tau}(\xi, x_0) \cdot x_1 d\xi=\ad(x_0)F_{\tau}(\xi, \ad(x_0)) (x_1) d\xi
\]
where $\ad(x_0)F_{\tau}(\xi, \ad(x_0))$ is defined as follows.
For fixed $\xi\notin\Gamma$, we take the Laurent expansion of $F_\tau(\xi,\eta)$ at $\eta=0$. 
Since its residue there is $1$, the product $\eta F_\tau(\xi,\eta)$ is a power series with constant term $1$. 
By evaluating it at $\eta=\operatorname{ad}(x_0)$, we obtain $\ad(x_0)F_{\tau}(\xi, \ad(x_0))$.
The one-form $\omega_{\KZB}$ is denoted by $\nu$ in \cite{Hai20}.

Another elliptic KZB one-form is given in the Brown--Levin presentation \cite{BrLe13} used by Matthes \cite{Mat16}.
We denote it by $\omega_{\KZB}^{\mathrm{BL}}$ and it is defined by
\[
\omega_{\KZB}^{\mathrm{BL}} = -2\pi i dr x_0 + x_0\Omega_{\tau}(\xi, x_0) \cdot x_1=  -2\pi i dr x_0 + \ad(x_0)\Omega_{\tau}(\xi, \ad(x_0))(x_1)
\]
where $\xi = s + r\tau$ and $\Omega_{\tau}(\xi, \eta) = e^{2\pi i r \eta} F_{\tau}(\xi, \eta)d\xi$. 

These two connection one-forms are related by a gauge transformation as follows.
\begin{lemma}\label{lem:kzb_hain_brle}
Let $g(\xi) = \exp(-2\pi i r x_0)$, viewed as a map into the exponential group of the completed free Lie algebra. The following
identity holds on $\C \setminus  \Gamma$.
    \[
    g^* \omega_{\KZB}^{\mathrm{BL}} = g(\xi) \omega_{\KZB}^{\mathrm{BL}} g(\xi)^{-1} + g(\xi) (d (g(\xi)^{-1})) = \omega_{\KZB}.
    \]
\end{lemma}
\begin{proof}
By direct computation, we obtain
    \begin{align*}
        &g^* \omega_{\KZB}^{\mathrm{BL}} = g(\xi) \omega_{\KZB}^{\mathrm{BL}} g(\xi)^{-1} + g(\xi) (d (g(\xi)^{-1}))\\
        &=g(\xi)( -2\pi i dr x_0 + \ad(x_0) e^{2\pi i r \ad(x_0)} F_{\tau}(\xi, \ad(x_0))(x_1)d\xi )g(\xi)^{-1} + 2\pi i dr x_0\\
        &=  e^{-2\pi i r \ad(x_0)} \ad(x_0) e^{2\pi i r \ad(x_0)} F_{\tau}(\xi, \ad(x_0))(x_1) d\xi \\
        &= \ad(x_0) F_{\tau}(\xi, \ad(x_0))(x_1)d\xi\\
        &= \omega_{\KZB}
    \end{align*}
    as desired.
\end{proof}

\begin{remark}
    $\omega_{\KZB}$ is quasi-periodic with respect to $\Gamma$-action on $\xi$, whereas $\omega_{\KZB}^{\BL}$ is periodic and descends to a one-form on $E_{\tau}^{\times}$ (cf.~\cite[Section~3.1.2]{Mat20}).
    
\end{remark}

\subsection{Arakelov Green functions on elliptic curves}\label{sec:arakelov}
Let $\tau \in \mathfrak{h}$ and  $\Gamma = \Z \oplus \Z \tau$ be the normalized lattice associated with $\tau$.  Set $E_\tau = \C /\Gamma$. The canonical Arakelov volume form on $E_{\tau}$ is given by
\[
\vol_{E_{\tau}} \coloneqq \frac{i}{2 \Im \tau } dz \wedge d\bar{z} = \frac{-1}{\tau - \bar{\tau}} dz \wedge d\bar{z}= \frac{1}{\Im \tau} dx \wedge dy, \quad \int_{E_{\tau}} \vol_{E_{\tau}} =1.
\]
Then, the Arakelov Green function $G_{\Ar}(x,y)$ on $E_{\tau}$ is defined as a Green function corresponding to the volume form $\vol_{E_{\tau}}$ which satisfies the following normalization condition:
\[
\int_{x \in E_{\tau}} G_{\Ar}(x,y) \vol_{E_{\tau}}(x) = \int_{y \in E_{\tau}} G_{\Ar}(x,y) \vol_{E_{\tau}}(y) = 0.
\]
More concretely, the Arakelov Green function is given by $ G_{\Ar}(x, y) = \frac{1}{2\pi i} g(x-y)$ where
\[
g(z) = -\frac{\tau - \bar{\tau}}{2\pi i} \sum_{\gamma \in \Gamma; \gamma \neq 0} \frac{\chi_z(\gamma)}{|\gamma|^2}, \quad \chi_z(\gamma) = \exp \left( \frac{2\pi i(z \bar{\gamma} - \bar{z} \gamma)}{\tau - \bar{\tau}}\right),
\]
that satisfies
\[
\frac{1}{2 \pi i} \bar{\partial} \partial g(z) = \delta_0 - \vol_{E_{\tau}}.
\]

\section{Main result}\label{sec:main}
We consider the following relatively simple situation. Let $\tau \in \mathfrak{h}$ be a point in the upper half-plane, which we fix throughout this section. 
Let $E_{\tau} = \C / \Gamma$ be the elliptic curve associated with the lattice $\Gamma = \Z \oplus \Z \tau \subset \C$. We put  $E_{\tau}^\times  \coloneqq E_{\tau} - \{0\}$. As a family of elliptic curves  $p\colon X \to B$, we take $X = E_{\tau} \times E_{\tau}$, $B=E_{\tau}$, and $p$ the projection onto the first  factor.
Let $s_0 \colon B \to X$ denote the zero section of $p$, i.e., $s_0(b) = (b,0)$ for any $b \in B$. 
Let $s_{\Delta}\colon B \to X$ be the diagonal  section of $p$, i.e., $s_{\Delta}(b) = (b,b)$ for any $b \in B$. 
We set $S \coloneqq \Im(s_0) \cup \Im(s_{\Delta})$ and $S^{\ast} \coloneqq S \setminus \Im(s_{0})= \Im(s_\Delta) \setminus \{(0,0)\}$.
Note that $\Im(s_0) \cap \Im(s_{\Delta}) =\{(0,0)\}$. 
Let $\xi$ and $z$ denote the coordinates on the base and the fiber induced by the standard coordinate on $\C$ respectively.

Throughout this section, we adopt the following convention. For the construction of the Green function, we work with the full product family $E_\tau \times E_\tau \to E_\tau$. 
For the construction of the Hodge correlator class with marked sections $s_0$ and $s_\Delta$, we restrict the base to $E_\tau^\times$, where $s_0$ and $s_\Delta$ are disjoint.
We extend the harmonic forms on the fibers by pulling them back along the
projection to the second factor.

In this situation, we first consider a Green function in the  family of elliptic curves $p\colon E_{\tau} \times E_{\tau} \to E_{\tau}$. The Gauss--Manin local system is the trivial local system $B \times H_1(E_{\tau}; \R) $ over $B$ with the trivial connection $\nabla_{GM} = d_{E_{\tau}}$. 
In this product family, the differential form $\nu$ is given by $\nu = d \Phi$, where $\Phi$ 
is  the Abel–Jacobi difference.
\[
\Phi \colon E_{\tau} \times E_{\tau} \times B  \to \mathrm{Alb}({E_{\tau}}); \quad (x,y,t) \mapsto [x-y].
\]
More concretely, the form $\nu$ is given by
\begin{align*}
    \nu = (\pr_1^*dz -  \pr_2^* dz) \otimes l + (\pr_1^*d\bar{z} -  \pr_2^* d\bar{z}) \otimes \bar{l}
\end{align*}
where $\pr_i\colon E_{\tau} \times E_{\tau} \to E_{\tau}$ is the $i$th projection and $l, \bar{l} \in H_1(E_{\tau}; \C)$ are the duals to $dz, d\bar{z}$ respectively.
The intersection form $H_1(E_{\tau}; \Z) \wedge H_1(E_{\tau}; \Z)\to \Z(1)$ induces the pairing $\langle- , - \rangle \colon \mathcal{H}^{-1,0} \times \mathcal{H}^{0,-1} \to \C$ defined by $\langle l, \bar{l}\rangle = \frac{-1}{\tau - \bar{\tau}}$. 
Therefore,
\begin{align*}
    &\langle \nu\wedge \nu\rangle^{[1,1]} =(- \pr_1^*dz\wedge  \pr_2^* d\bar{z} + \pr_1^*d\bar{z} \wedge \pr_2^* dz) \langle l, \bar{l} \rangle\\
    &= \frac{-1}{\tau - \bar{\tau}} \cdot (- \pr_1^*dz\wedge \pr_2^* d\bar{z} + \pr_1^*d\bar{z} \wedge \pr_2^* dz)\\
    &=-\pr_1^*dz\wedge \pr_2^* dz^{\vee} + \pr_1^*dz^{\vee} \wedge \pr_2^* dz
\end{align*}
where we set $dz^\vee = -d\bar{z}/(\tau - \bar{\tau})$.
\begin{lemma}
    Let $p \colon X=E_{\tau} \times E_{\tau} \to B=E_{\tau}$ be the projection onto the first factor and $s_{0}\colon E_{\tau} \to  E_{\tau} \times E_{\tau}$ be the zero section of $p$, i.e., $s_0(\xi)=(\xi,0)$ for $\xi \in E_{\tau}$. Then, a Green current $G_{s_0}(x,y)$ on $X\times_B X \cong B \times E_{\tau} \times  E_{\tau}$ which solves the equation
    \[
    \bar{\partial} \partial G_{s_0}(x,y) = \delta_{\Delta} - \delta_{S_0} - \langle \nu,\nu\rangle^{[1,1]}
    \]
    is given by (the pullback of) a Green function $G_0(x,y)$ on $E_{\tau} \times E_{\tau}$ up to an additive constant. Here, the Green function $G_0(x,y)$ is a solution of the following equation
    \[
    \bar{\partial} \partial G_0(x,y) =\delta_{\Delta_{E_\tau}} - \pr_1^*\delta_0 - \pr_2^* \delta_0 + \pr_1^*dz\wedge \pr_2^* dz^{\vee} - \pr_1^*dz^{\vee} \wedge \pr_2^* dz
    \]
\end{lemma}
\begin{proof}
    Since we consider the trivial fiber bundle $p\colon E_{\tau} \times E_{\tau} \to E_{\tau}$, the relative diagonal $\Delta \subset X \times_B X \cong B \times E_{\tau} \times E_{\tau}$ is constant with respect to $\xi \in B=E_{\tau}$. Therefore, in the defining equation of $G_{s_0}(x,y)$, no term depends on the base space. This means that a fiberwise Green function $G_{s_0}(x,y)$ can be constructed via the Arakelov Green function $G_{\Ar}(x,y)$ on $E_{\tau} \times E_{\tau}$ by setting $G_0(x,y) = G_{\Ar}(x,y) - G_{\Ar}(0,y)-G_{\Ar}(x,0) + C(\xi)$ as in \cite[Section~3.1, (3.2)]{Gon19}. By construction, the Green function smoothly varies on $\xi$ and satisfies the defining differential equation for each $\xi$. Here, $C(\xi)$ is a harmonic function on  $E_{\tau}$ and so is a constant function. This completes the proof.
\end{proof}

In our situation, the Hodge correlator class $\mathbf{G}$ is expressed as
\[
\mathbf{G} = 	\mathbf{G}_{0,0} + \sum_{s,t \geq 0} z^s w^t ((z dw - wdz) \wedge (s + t +1) \mathbf{G}_{s+1, t+1}  + ( w \partial - z \bar{\partial}) \mathbf{G}_{s+1, t+1}).
\]
Here, note that  $\partial'= \partial$ and $\partial'' = \bar{\partial}$ hold since the Gauss--Manin connection is now the trivial flat connection.
Let $\mathbf{G}'$ denote the restriction of $\mathbf{G}$ to $B\times \C_{\twi}$, where $\C_{\twi}=\{(1-u,u) \in \C^2\} \subset \C^2$ is the twistor line. Its restriction to $u = 1$ gives rise to the following connection $1$-form
\begin{align}
\mathbf{G}'|_{u=1} &= 	\mathbf{G}_{0,0} + \sum_{t \geq 0}\partial \mathbf{G}_{1, t+1}.
\end{align}

In what follows, we often identify the value of the diagonal section $s_{\Delta}$ at $\xi \in E_\tau$ with the point $\xi$ itself since $s_{\Delta}$ satisfies $\pr_2 \circ s_{\Delta} = \id$ on $E_\tau$.
In the explicit formulas for $\mathbf{G}'|_{u=1}$ below, we suppress the common Tate twist $\R(-1)$ in $\pi^*\CLie_{X,S^*}(-1)$ for simplicity.

\begin{lemma}\label{lem:G00}
Let $p \colon X=E_{\tau}^\times \times E_{\tau} \to B=E_{\tau}^\times$ be the projection onto the first factor with its sections $s_0$ and $s_\Delta$, and  $S^{\ast} = S - s_0$. 
Let $dz, d\bar{z} \in H^1_{\dR}(E_{\tau}; \C)$ be the $1$-forms descending from those on the coordinates on $\C$. Let $l, \bar{l} \in H_1(E_{\tau};\C)$ denote the first homology classes dual to $dz, d\bar{z}$ respectively. 
Then, the Hodge bidegree $(0,0)$ part of the class $\mathbf{G}$ is given by
\[
\mathbf{G}_{0,0} = d\xi \otimes (X_\xi \otimes l)_{\calC} + d \bar{\xi} \otimes (X_\xi \otimes \bar{l})_{\calC} 
\]
where $\xi$ denotes a local coordinate  on the base $E_{\tau}^\times$ induced by the standard one on $\C$.
\end{lemma}

\begin{proof}
Only words of the following forms contribute to the term $\mathbf{G}_{0,0}$:
\[
(s_{\Delta} \otimes dz)_\calC, \quad (s_{\Delta} \otimes d\bar{z})_\calC, \quad (\alpha_1\otimes \alpha_2\otimes \alpha_3)_\calC\quad (\alpha_1, \alpha_2, \alpha_3 \in H^1(X_b; \C)).
\]
The first two cyclic
words give rise to the weights  $\CorH(\{s_{\Delta}\}\otimes dz) = s^*_\Delta dz =d\xi$ and $\CorH(\{s_{\Delta}\}\otimes d\bar{z}) = s^*_\Delta d\bar z =d\bar \xi$, respectively.
In the third case, all three one-forms are pulled back from the second factor, so their wedge product vanishes because $E_\tau$ has real dimension two.
\end{proof}

\begin{lemma}\label{lem:g_11}
The following identity holds.
	\[
	\partial \mathbf{G}_{1,1} = \left(\frac{1}{2 \pi i} \sum_{\gamma \in \Gamma \setminus \{0\}} \frac{\chi_{\xi}(\gamma)}{\gamma} \right)   ([l, l^{\vee}]  \otimes   X_\xi )_{\calC} d\xi 
	\]
    where $l^\vee=-(\tau - \bar{\tau}) \bar{l}$ is the dual to $dz^\vee = -d\bar{z}/(\tau - \bar{\tau})$.
\end{lemma}

\begin{proof}
Recall the normalization condition of the Arakelov Green function:
	\[
	\int_{z \in E_{\tau}} G_{\Ar}(w, z) dz \wedge d \bar{z} =0.
	\]
    The contribution to the part of $\mathbf{G}_{1,1}$ only comes from the cyclic words $(\{\xi\} \otimes dz \otimes d\bar{z})_{\calC}$ and $(\{\xi\} \otimes d\bar{z} \otimes dz)_{\calC}$. 
	Thus, 
	\begin{align*}
	&\partial \mathbf{G}_{1,1} =\partial \left( \int_{z \in E_{\tau}} G_{0}(\xi,z) dz \wedge d \bar{z}\right) ([l, \bar{l}]  \otimes   X_\xi )_{\calC} \\
    &= \partial  \left( \int_{z \in E_{\tau}} (G_{\Ar}(\xi, z) - G_{\Ar}(0, z) - G_{\Ar}(\xi, 0) + C) dz \wedge d \bar{z}\right)([l, \bar{l}]  \otimes   X_\xi )_{\calC}\\
    &= -(\tau - \bar{\tau})\cdot \partial \left( -G_{\Ar}(\xi,0) \right) ([l, \bar{l}]  \otimes   X_\xi )_{\calC}\\
    &= \left(\frac{1}{2 \pi i} \sum_{\gamma \in \Gamma \setminus \{0\}} \frac{\chi_{\xi}(\gamma)}{\gamma} \right)   ([l, l^{\vee}]  \otimes   X_\xi )_{\calC}d\xi
	\end{align*}
    where we set $l^{\vee} = -(\tau - \bar{\tau}) \bar{l}$.
\end{proof}

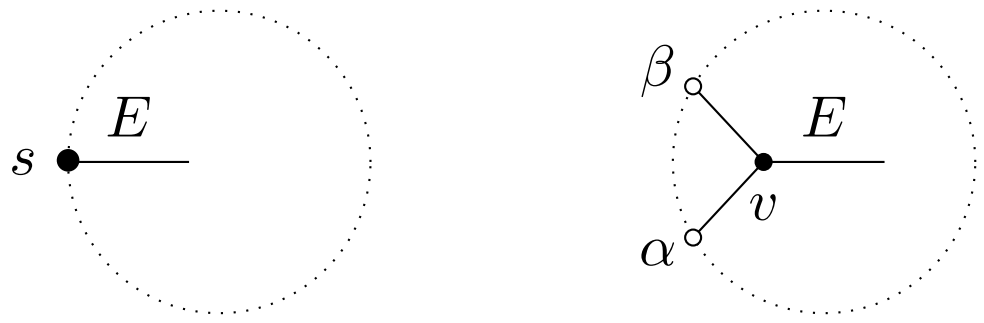
\begin{figure}
\centering
\begin{tikzpicture}
\begin{scope}
	\draw[dotted] (0,0) circle (1cm);
	\draw (-1,0) -- (-0.2,0);
	\node at (-1.3, 0) {$s$};
	\node at (-1,0) {$\bullet$};
	\node at (-0.6, 0.3) {$E$};
	\end{scope}
	\begin{scope}[xshift=4cm]
		\draw[dotted] (0,0) circle (1cm);
		\coordinate (P) at (150:1cm);
		\coordinate (Q) at (210:1cm);
		\coordinate (a) at (-0.4,0);
		\coordinate (b) at (0.4, 0);
		\draw (P) -- (a);
		\draw (Q) -- (a);
	\draw (a) -- (b);
	\draw[fill=white] (P) circle (1.5pt);
	\draw[fill=white] (Q) circle (1.5pt);
	\draw[fill=black] (a) circle (1.5pt);
	\node at (0, 0.3) {$E$};
	\node at (-0.4, -0.3) {$v$};
	\node at (-1.1, -0.6) {$\alpha$};
	\node at (-1.1, 0.6) {$\beta$};
	\end{scope}
\end{tikzpicture}
\caption{A part of a Feynman diagram that gives rise to a section-dependent form associated to an edge $E$}
\label{fig:a_dependent}
\end{figure}

\begin{proposition}
Using the relation  $X_0 =  - X_\xi - [l, l^{\vee}]$, for each integer $t \geq 1$, we have
\[
\partial \mathbf{G}_{1, t+1} = \left(\frac{(-1)^{t+1}}{2 \pi i} \left(\frac{\tau - \bar{\tau}}{2 \pi i} \right)^{t} \sum_{\gamma \in \Gamma \setminus \{0\}} \frac{\chi_{\xi}(\gamma)}{\gamma^{t+1}} \right) \sum_{i+j=t} (-1)^i \binom{t}{i}  (X_0  \otimes \bar{l}^{\otimes i} \otimes  X_\xi \otimes \bar{l}^{\otimes j})_{\calC} d\xi 
\]
\end{proposition}
\begin{proof}
	In the term $\partial \mathbf{G}_{1, t+1}$, by Hodge bidegree, there are only three types of integrands appearing in $\CorH$, as follows:
    \begin{enumerate}
        \item Two $\partial G_0(\xi,w)$ and the remaining $t$ terms are all $d\bar{z}$.
        \item One $\partial G_0(\xi,w)$, one $dz \wedge dz^{\vee}$, and the remaining $t$ terms are all $d\bar{z}$.
        \item Two $dz \wedge dz^{\vee}$, and the remaining $t$ terms are all $d\bar{z}$.
    \end{enumerate}
     Due to the degree of the differential forms, $\partial \mathbf{G}_{1,t+1} = \partial_{\xi} \mathbf{G}_{1, t+1}$ and it suffices to consider the $\xi$ dependent terms in $\mathbf{G}_{1, t+1}$. Therefore, case (iii) need not be considered.
     Then, the Feynman diagrams reduce to those depicted in Figure~\ref{fig:feynman_g_1,t+1} up to sign, since the integral associated with a Feynman graph that has an internal vertex adjacent to two external vertices labeled identically vanishes. 
     
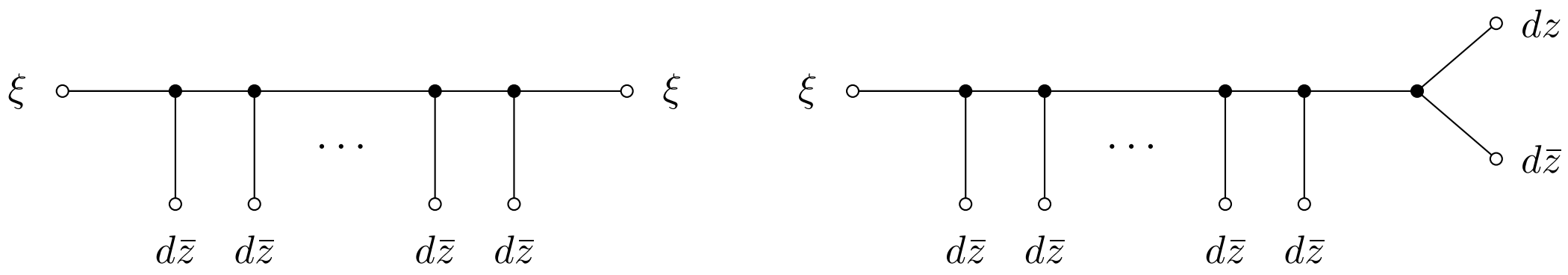
\begin{figure}[h]
\centering
\begin{tikzpicture}
\begin{scope}
\draw (0,0) -- (1,0);
\coordinate (A) at (0,0);
\coordinate (x1) at (1,0);
\coordinate (x2) at (1.7,0);
\coordinate (xpq1) at (3.3,0);
\coordinate (xpq) at (4,0);
\coordinate (w1) at (1,-1);
\coordinate (w2) at (1.7,-1);
\coordinate (wpq1) at (3.3,-1);
\coordinate (wpq) at (4,-1);
\coordinate (O) at (5,0);
\draw (A) -- (O);
\draw (x1) -- (w1) (x2) -- (w2) (xpq1) -- (wpq1) (xpq) -- (wpq);
\foreach \p in {x1, x2, xpq1, xpq}{
\draw[fill=black] (\p) circle (1.5pt);
}
\foreach \p in {A, w1, w2, wpq1, wpq, O}{
\draw[fill=white] (\p) circle (1.5pt);
}
\node at (2.5, -0.5) {$\cdots$};
\node at (-0.4, 0) {\small $\xi$};
\node at (5.4, 0) {\small $\xi$};
\node at (1, -1.4) {\small $d\bar{z}$};
\node at (1.7, -1.4) {\small $d\bar{z}$};
\node at (3.3, -1.4) {\small $d\bar{z}$};
\node at (4, -1.4) {\small $d\bar{z}$};
\end{scope}
\begin{scope}[xshift=7cm]
\draw (0,0) -- (1,0);
\coordinate (A) at (0,0);
\coordinate (x1) at (1,0);
\coordinate (x2) at (1.7,0);
\coordinate (xpq1) at (3.3,0);
\coordinate (xpq) at (4,0);
\coordinate (w1) at (1,-1);
\coordinate (w2) at (1.7,-1);
\coordinate (wpq1) at (3.3,-1);
\coordinate (wpq) at (4,-1);
\coordinate (dz) at (5.7, 0.6);
\coordinate (dbz) at (5.7, -0.6);
\coordinate (O) at (5,0);
\draw (A) -- (O);
\draw (x1) -- (w1) (x2) -- (w2) (xpq1) -- (wpq1) (xpq) -- (wpq);
\draw (O) -- (dz);
\draw (O) -- (dbz);
\foreach \p in {x1, x2, xpq1, xpq, O}{
\draw[fill=black] (\p) circle (1.5pt);
}
\foreach \p in {A, w1, w2, wpq1, wpq,  dz, dbz}{
\draw[fill=white] (\p) circle (1.5pt);
}
\node at (2.5, -0.5) {$\cdots$};
\node at (-0.4, 0) {\small $\xi$};
% \node at (5.4, 0) {\small $0$};
\node at (1, -1.4) {\small $d\bar{z}$};
\node at (1.7, -1.4) {\small $d\bar{z}$};
\node at (3.3, -1.4) {\small $d\bar{z}$};
\node at (4, -1.4) {\small $d\bar{z}$};
\node at (6.1, 0.6) {\small $dz$};
\node at (6.1, -0.6) {\small $d\bar{z}$};
\end{scope}
\end{tikzpicture}
\caption{Feynman diagrams appearing in $\mathbf{G}_{1,t+1}$.}
\label{fig:feynman_g_1,t+1}
\end{figure}
An argument similar to \cite[pp.~94--95]{Gon19} further reduces the contributing diagrams to the one shown in
Figure~\ref{fig:feynman_partial_g_1,t+1} where we assign the differential of the Arakelov Green function $G_{\Ar}$ associated with $\vol_{E_{\tau}}$ to the edges of the diagram.   
     \begin{figure}[h]
\centering
\begin{tikzpicture}
\begin{scope}
\draw (0,0) -- (1,0);
\coordinate (A) at (0,0);
\coordinate (x1) at (1,0);
\coordinate (x2) at (1.7,0);
\coordinate (xpq1) at (3.3,0);
\coordinate (xpq) at (4,0);
\coordinate (w1) at (1,-1);
\coordinate (w2) at (1.7,-1);
\coordinate (wpq1) at (3.3,-1);
\coordinate (wpq) at (4,-1);
\coordinate (O) at (5,0);
\draw (A) -- (O);
\draw (x1) -- (w1) (x2) -- (w2) (xpq1) -- (wpq1) (xpq) -- (wpq);
\foreach \p in {x1, x2, xpq1, xpq}{
\draw[fill=black] (\p) circle (1.5pt);
}
\foreach \p in {A, w1, w2, wpq1, wpq, O}{
\draw[fill=white] (\p) circle (1.5pt);
}
\node at (2.5, -0.5) {$\cdots$};
\node at (-0.4, 0) {\small $0$};
\node at (5.4, 0) {\small $\xi$};
\node at (1, -1.4) {\small $d\bar{z}$};
\node at (1.7, -1.4) {\small $d\bar{z}$};
\node at (3.3, -1.4) {\small $d\bar{z}$};
\node at (4, -1.4) {\small $d\bar{z}$};
\end{scope}
\end{tikzpicture}
\caption{A Feynman diagram we use to compute the coefficients in  $\partial \mathbf{G}_{1,t+1}$ assigning $\partial G_{\Ar}$ to edges.}
\label{fig:feynman_partial_g_1,t+1}
\end{figure}
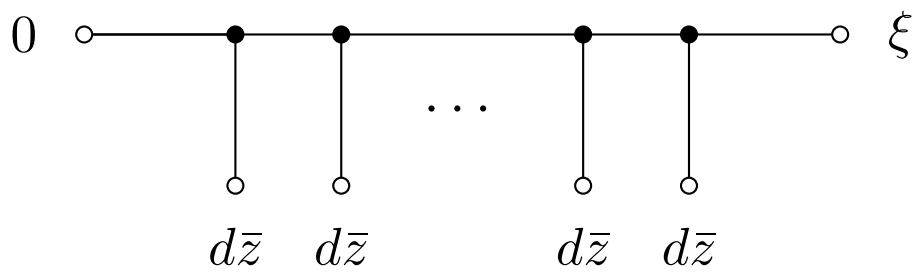
     That is, the contributions of the Hodge correlators to $\partial_{\xi} \mathbf{G}_{1, t+1}$ arise from the sums of terms of the form
   \[
   {\CorH}_{,\Ar}(T; \Or_T)((\{0\} \otimes \{\xi\} \otimes d\bar{z}^{\otimes t})_{\calC})\cdot (X_0 \otimes X_\xi \otimes \bar{l}^{\otimes t})_{\calC}
   \]
   and those obtained by permuting $X_0, X_\xi$, and $\bar{l}$. 
   Here ${\CorH}_{,\Ar}$ denotes the Hodge correlator map obtained from ${\CorH}$ by replacing $G_0(x,y)$ with $G_{\Ar}(x,y)$ and we set $X_0 = - X_\xi - [l, l^\vee]$.
   Note that $|\Aut(W)|=1$ for $W= (\{0\} \otimes \{\xi\} \otimes d\bar{z}^{\otimes t})_{\calC}$. 
   For completeness, we briefly explain why this holds. 
   By \cite[Lemma~9.7]{Gon19}, we can replace the Green function $G_0$ assigned to the edges by $G_{\Ar}$ without changing the Hodge correlator map except for the edges $E$ depicted in Figure~\ref{fig:a_dependent}. 
   For such an edge $E$, we assign
   \[
   G_0(x,y) = G_{\Ar}(x,y) - G_{\Ar}(0,y) - G_{\Ar}(x,0) +C 
   \]
   to the edge $E$.
   By an argument similar to that in the proof of Lemma~\ref{lem:g_11},
   a Feynman diagram in the left of Figure~\ref{fig:feynman_g_1,t+1} reduces to diagrams obtained from it by replacing the vertices labeled  $\xi$ with vertices labeled either $0$ or $\xi$. 
   When both vertices are labeled $0$, or both are labeled $\xi$, the resulting Feynman integral does not depend on $\xi \in E_{\tau}$, and so 
    only Feynman diagrams as in Figure~\ref{fig:feynman_partial_g_1,t+1} contribute to $\partial \mathbf{G}_{1,t+1}$ from the left diagram of Figure~\ref{fig:feynman_g_1,t+1}. 
   By combining the contribution from the right diagram of Figure~\ref{fig:feynman_g_1,t+1}, 
   the edges $E$ taken together give rise to the integrands with cyclic words of the form
   \[
   (-G_{\Ar}(0, z) \wedge \cdots) ((X_\xi + [l, l^\vee])\otimes \cdots )_\calC = (G_{\Ar}(0, z) \wedge \cdots) (X_0 \otimes \cdots )_\calC
   \]
   where $\cdots$ represents the contributions from the parts other than the edges $E$ under consideration.
The computation of the weight associated with the Feynman diagram in Figure~\ref{fig:feynman_partial_g_1,t+1} is essentially the same as  \cite[Proposition~11.8]{Gon19} except for the combinatorial factor and the sign.
     With the edge ordering prescribed in Section~\ref{sec:dec_tree}, the tree considered as a plane trivalent tree in Figure~\ref{fig:feynman_partial_g_1,t+1} contributes the integrand below with a plus sign. 
     \[
     \kappa_T = \frac{1}{(2\pi i)^{t+1}} g(\xi - x_1) \bigwedge_{s=1}^t d\bar{x}_s \wedge \partial g(x_s - x_{s+1}).
     \]
     Here, the integration variables are $x_1,\ldots,x_t$, and the endpoint $x_{t+1}$ is fixed at $0$.
     Thus, we obtain
     \begin{equation}\label{eq:coeff_g1t+1}
     \partial_{\xi} \int_{E_{\tau}^{t}} \kappa_T =\partial_{\xi} \left( \frac{(-1)^{t+1}}{2\pi i} \left(\frac{\tau -\bar{\tau}}{2 \pi i} \right)^{t+1} \sum_{\gamma \in \Gamma \setminus \{0\}} \frac{\chi_{\xi}(\gamma)}{\gamma^{t+1}\bar{\gamma}}\right) =  \frac{(-1)^{t+1}}{2\pi i} \left(\frac{\tau -\bar{\tau}}{2 \pi i} \right)^{t} \sum_{\gamma \in \Gamma \setminus \{0\}} \frac{\chi_{\xi}(\gamma)}{\gamma^{t+1}} d\xi.
     \end{equation}
    Note that $(\tau - \bar{\tau})\vol_{E_{\tau}} = d\bar{z} \wedge dz$, $\partial_z \chi_z(\gamma) = \frac{2\pi i}{\tau - \bar{\tau}}\cdot \bar{\gamma}\cdot \chi_z(\gamma)$, and
    \[
    \int_{w \in E_{\tau}}\chi_{z-w}(\gamma) \chi_w(\gamma') \vol_{E_{\tau}} = \chi_z(\gamma) \delta_{0, \gamma-\gamma'}.
    \]
    The remaining task is to calculate the sum of all cyclic words in $V_{X,S^*}$ whose coefficient is \eqref{eq:coeff_g1t+1}. This can be done by summing over all the decorations of the trivalent trees obtained from the plane trivalent tree in Figure~\ref{fig:feynman_partial_g_1,t+1} by flipping the external $d\bar{z}$ labeled edges upward around their adjacent internal vertices with sign corresponding to the number of flipped edges. More concretely, choose $i$ of the $t$ external edges labelled by $d\bar z$ and flip them upward. All $\binom{t}{i}$ choices give the same cyclic word
    decoration $(X_0  \otimes \bar{l}^{\otimes i} \otimes  X_\xi \otimes \bar{l}^{\otimes j})_{\calC}$. 
    Each flip moves one  external edge past an odd number of edges in the boundary ordering and hence reverses the sign, giving the coefficient $(-1)^i\binom{t}{i}$.
    Taking the  sum over all $i$, we obtain the claimed identity.
\end{proof}

For $W\in\CLie_{X,\{\xi\}}$, 
we compute $\kappa_\xi(W(l,l^\vee, X_0))$ in the presentation with generators $l,l^\vee,X_0$, using $X_\xi=-X_0-[l,l^\vee]$. 
Since $\kappa_\xi(W(l,l^\vee, X_0))(X_\xi)=0$, the derivation $\kappa_\xi(W(l,l^\vee, X_0))$ descends to a derivation $\bar\kappa_\xi(W)$ of $\overline{L}_{X,\{0\}} \cong L_X$ via the quotient $\overline{L}_{X,\{0, \xi\}}/(X_\xi)$.
Therefore, we obtain the map
\begin{equation}\label{eq:bar_kappa}
\bar\kappa_\xi\colon\CLie_{X,\{\xi\}}
\rightarrow \Der(\overline{L}_{X,\{0\}}).
\end{equation}

\begin{lemma}\label{lem:bar_kappa}
    We have the following.
    \begin{enumerate}
    \item $\bar{\kappa}_\xi((X_\xi \otimes l)_\calC)=\ad(l),\quad \bar{\kappa}_\xi((X_\xi \otimes \bar{l})_\calC)=\ad(\bar{l})$
        \item $\displaystyle\bar{\kappa}_\xi(([l, l^{\vee}]  \otimes   X_\xi )_{\calC}) = -\ad(X_0)$.
        \item $\displaystyle\bar{\kappa}_\xi\left(\sum_{i+j=t} (-1)^i \binom{t}{i}  (X_0  \otimes \bar{l}^{\otimes i} \otimes  X_\xi \otimes \bar{l}^{\otimes j})_{\calC} \right)= \ad(\ad(\bar{l})^t(X_0))$
    \end{enumerate}
\end{lemma}
\begin{proof}
 Since we take the quotient by the ideal generated by $X_\xi=-X_0 - [l, l^{\vee}]$, by setting $X_\xi=0$, only the terms arising from the action of the differentials with respect to $X_0, l ,l^{\vee}$ on the $X_{\xi}$ part survive in the image of $\bar{\kappa}_\xi$.\\
(i)  A direct computation shows that
\[
\frac{\partial}{\partial X_0}(X_\xi \otimes l)_\calC \equiv -l, \quad  \frac{\partial}{\partial l}(X_\xi \otimes l)_\calC \equiv -l^\vee l + l l^\vee = [l, l^\vee], \quad \frac{\partial}{\partial l^{\vee}}(X_\xi \otimes l)_\calC \equiv - l l + ll = 0
\]
where we use  the relation $X_\xi = - X_0 - [l, l^\vee]$ and $\equiv$ denotes congruence modulo $(X_\xi)$. Hence, $\bar{\kappa}_\xi((X_\xi \otimes l)_\calC)$ is given by
\[
X_0 \mapsto [X_0, -l],\quad l \mapsto 0, \quad l^\vee \mapsto [l, l^\vee].
\]
(ii) Similarly, by direct computation,
\begin{align*}
&\frac{\partial}{\partial X_0} ([l, l^{\vee}]  \otimes   X_\xi )_{\calC} \equiv -[l,l^{\vee}]= X_0,\\
&\frac{\partial}{\partial l}  ([l, l^{\vee}]  \otimes   X_\xi )_{\calC} \equiv -l^{\vee}[l, l^\vee] +  [l,l^{\vee}] l^\vee = - [l^\vee, [l, l^\vee]] = [l^{\vee}, X_0],\\
&\frac{\partial}{\partial l^{\vee}}  ([l, l^{\vee}]  \otimes   X_\xi )_{\calC} \equiv - [l,l^\vee] l+l [l,l^\vee] =-[[l,l^\vee], l] = [ X_0, l].
\end{align*}
Thus, $\bar{\kappa}_\xi(([l, l^{\vee}]  \otimes   X_\xi )_{\calC})$ is given by
\[
X_0 \mapsto [X_0, X_0] =0, \quad l \mapsto - [ X_0, l], \quad l^{\vee} \mapsto [l^{\vee}, X_0]
\]
and so $\bar{\kappa}_\xi(([l, l^{\vee}]  \otimes   X_\xi )_{\calC}) =  -\ad(X_0)$ as desired.\\
(iii) 
Similarly, by considering the differentials acting on $X_\xi = - X_0 - [l,l^\vee]$, the image of $\bar{\kappa}_\xi$ is given by
\begin{align*}
&X_0 \mapsto -\left[X_0, \sum_{i+j=t} (-1)^i \binom{t}{i} \bar{l}^{\otimes j} \otimes X_0 \otimes \bar{l}^{\otimes i}\right], \\
&l \mapsto  \left[\sum_{i+j=t} (-1)^i \binom{t}{i} \bar{l}^{\otimes j} \otimes X_0 \otimes \bar{l}^{\otimes i}, l\right],\quad l^{\vee} \mapsto - \left[l^{\vee}, \sum_{i+j=t} (-1)^i \binom{t}{i} \bar{l}^{\otimes j} \otimes X_0 \otimes \bar{l}^{\otimes i}\right].
\end{align*}
By Lemma~\ref{lem:appendix1}, we conclude that the image of $\bar{\kappa}_\xi$ is exactly given by $\ad(\ad(\bar{l})^t(X_0))$. 
\end{proof}
Write $L=\overline{L}_{X,\{0\}}\cong L_X$, and let $L^\bullet$
denote its lower central series. In what follows, we use the notation
\[
\mathcal D'^1(E_\tau)\hat{\otimes} L
\coloneqq
\varprojlim_k
\bigl(\mathcal D'^1(E_\tau)\otimes (L/L^k)\bigr).
\]
By Lemma~\ref{lem:bar_kappa}, the derivations occurring in
$\bar{\kappa}_\xi(\mathbf{G}'|_{u=1})$ are inner derivations.
Identifying $L$ with its image under
$\ad\colon L\to\Der(L)$ and combining the preceding computations,
we obtain the following explicit formula.

\begin{theorem}\label{thm:main_sub}
As an element of $\mathcal{D}^{\prime 1}(E_{\tau}) \hat{\otimes}  \overline{L}_{X,\{0\}}$, the following identity holds.
\[
    \bar{\kappa}_\xi \left(\mathbf{G}'|_{u=1}\right) = l d\xi  + \bar{l} d\bar{\xi} + \sum_{t=0}^{\infty} \left(\frac{(-1)^{t+1}}{2 \pi i} \left(\frac{\tau - \bar{\tau}}{2 \pi i} \right)^{t} \sum_{\gamma \in \Gamma \setminus \{0\}} \frac{\chi_{\xi}(\gamma)}{\gamma^{t+1}} \right) \ad(\bar{l})^t(X_0) d\xi
    \]
\end{theorem} 

Using the notation as in Section~\ref{sec:preliminaries}, one obtains the following explicit formula of $\bar{\kappa}_\xi\left(\mathbf{G}'|_{u=1}\right)$ in terms of the Eisenstein--Kronecker--Lerch series.
\begin{theorem}\label{thm:main}
The one-form $\bar{\kappa}_\xi\left(\mathbf{G}'|_{u=1}\right)$ has the following generating series representation in terms of the Eisenstein--Kronecker--Lerch series:
    \[
    \bar{\kappa}_\xi\left(\mathbf{G}'|_{u=1}\right) =   2\pi i\mathsf{t} dr - \mathsf{t}  K_1(\mathsf{t}, \xi, 1) \cdot  \mathsf{a} d\xi \in \mathcal{D}'^1(E_{\tau}) \hat{\otimes} L_{X}
    \]
    where we set $\mathsf{a} = -(l + \bar{l})$, $\mathsf{t} =- \frac{\tau - \bar{\tau}}{2\pi i} \bar{l}$ and $dr = (d\xi - d\bar{\xi})/(\tau - \bar{\tau})$. Here, we put $\xi = s + r\tau$ $(s, r \in [0,1))$.
\end{theorem}
\begin{proof}
Recall that the dual $l^\vee$ to $dz^\vee$ is given by $l^\vee = -(\tau - \bar{\tau}) \bar{l}$. 
Thus, 
\[
[l, l^{\vee}] = [l, -(\tau - \bar{\tau}) \bar{l}]  = [(\tau - \bar{\tau}) \bar{l}, l],
\]
and so we have
\[
\frac{1}{2\pi i } X_0 = -\frac{1}{2\pi i} [l, l^{\vee}] = -\left[\frac{\tau - \bar{\tau}}{2 \pi i} \bar{l}, l\right]=  [\mathsf{t}, l]
\]
under the relation $X_0 + [l,l^\vee] = 0$.
Therefore,
\begin{align*}
&\frac{1}{2\pi i} \sum_{t=0}^{\infty}(-1)^{t+1} \left( \frac{\tau - \bar{\tau}}{2 \pi i}\right)^{t} \sum_{\gamma \in \Gamma \setminus \{0\}} \frac{\chi_\xi(\gamma)}{\gamma^{t+1}} \ad(\bar{l})^t(X_0)d\xi  \\
&=   \sum_{t=0}^{\infty}(-1)^{t+1} \left( \frac{\tau - \bar{\tau}}{2 \pi i}\right)^{t} \sum_{\gamma \in \Gamma \setminus \{0\}} \frac{\chi_{-\xi}(-\gamma)}{\gamma^{t+1}} \ad(\bar{l})^t([\mathsf{t}, l])d\xi \\
&=  \sum_{t=0}^{\infty} \left( \frac{\tau - \bar{\tau}}{2 \pi i}\right)^{t} \sum_{\gamma \in \Gamma \setminus \{0\}} \frac{\chi_{-\xi}(\gamma)}{\gamma^{t+1}} \ad(\bar{l})^t([\mathsf{t}, l])d\xi \\
&=  \sum_{t=0}^{\infty}  \sum_{\gamma \in \Gamma \setminus \{0\}} \frac{\chi_{-\xi}(\gamma)}{\gamma^{t+1}} (-\ad(\mathsf{t}))^t([\mathsf{t}, l]) d\xi \\
&= \ad(\mathsf{t}) \left(\sum_{\gamma \in \Gamma \setminus \{0\}} \frac{\chi_{-\xi}(\gamma)}{\gamma + \ad(\mathsf{t})}\right) l d\xi 
\end{align*}
Since $\ad(\mathsf{t})(l) = [\mathsf{t}, l] = [\mathsf{t}, l +\bar{l}]$, by setting $\mathsf{a}=-(l + \bar{l})$, we obtain
\begin{equation}
\frac{1}{2\pi i} \sum_{t=0}^{\infty}(-1)^{t+1} \left( \frac{\tau - \bar{\tau}}{2 \pi i}\right)^{t} \sum_{\gamma \in \Gamma \setminus \{0\}} \frac{\chi_{\xi}(\gamma)}{\gamma^{t+1}} \ad(\bar{l})^t(X_0)d\xi  =  -\mathsf{t} \left(\sum_{\gamma \in \Gamma \setminus \{0\}} \frac{\chi_{-\xi}(\gamma)}{\gamma + \mathsf{t}}\right) \cdot \mathsf{a} d\xi.
\end{equation}
Therefore,
\begin{align*}
    &\bar{\kappa}_\xi\left(\mathbf{G}'|_{u=1}\right) = l d\xi + \bar{l} d\bar{\xi} - \mathsf{t} \left(\sum_{\gamma \in \Gamma \setminus \{0\}} \frac{\chi_{-\xi}(\gamma)}{\gamma + \mathsf{t}}\right) \cdot \mathsf{a} d\xi= l d\xi + \bar{l} d\bar{\xi}+ \mathsf{a} d\xi  -\mathsf{t} \left(\sum_{\gamma \in \Gamma} \frac{\chi_{-\xi}(\gamma)}{\gamma + \mathsf{t}}\right) \cdot \mathsf{a} d\xi\\
    &= \bar{l} (d\bar{\xi}-d\xi ) - \mathsf{t} \left(\sum_{\gamma \in \Gamma} \frac{\chi_{-\xi}(\gamma)}{\gamma + \mathsf{t}}\right) \cdot \mathsf{a} d\xi= 2\pi i \mathsf{t} dr - \mathsf{t}  K_1(\mathsf{t}, \xi, 1) \cdot  \mathsf{a} d\xi
\end{align*}
as desired. 
\end{proof}

\begin{corollary}\label{cor:main}
The image under $\bar\kappa_\xi$ of the restriction of the Hodge correlator class to $u=1$ is given by
\[
\bar{\kappa}_\xi\left(\mathbf{G}'|_{u=1}\right) = -\omega_{\KZB}^{\mathrm{BL}}|_{x_0 \mapsto \mathsf{t}, x_1 \mapsto  \mathsf{a}}.
\]
Here the substitution sends $x_0$ to $\mathsf{t}$
and $x_1$ to $\mathsf{a}$.
\end{corollary}
\begin{proof}
By Theorem~\ref{thm:main}, it suffices to show the identity
\[
\Omega_{\tau}(\xi, \eta) = e^{2\pi i r \eta}F_{\tau}(\xi, \eta) d\xi = K_1(\eta, \xi,1) d \xi.
\]
It follows from Lemma~\ref{lem:Jacobi_eisen}. Indeed, we have
\begin{align*}
    &e^{2\pi i r \eta}F_{\tau}(\xi, \eta) = \exp\left(\frac{2\pi i(\xi - \bar{\xi}) \eta }{\tau -\bar{\tau}}\right) F_{\tau}(\xi, \eta) = \exp\left(\frac{2\pi i(\xi - \bar{\xi}) \eta }{\tau -\bar{\tau}}\right)F_{\tau}(\eta, \xi) = K_1(\eta, \xi, 1).
\end{align*}
\end{proof}

\begin{remark}
    Under the identification between $L_X$ and $\mathbb{L}(x_0,x_1)$, Corollary~\ref{cor:main} implies the identity
    \[
    d - \bar{\kappa}_\xi\left(\mathbf{G}'|_{u=1}\right) = d + \omega^\BL_\KZB.
    \]
    The connection on the right-hand side is flat (cf.~\cite[Section~3.1.3]{Mat20}).
\end{remark}

\subsection*{Acknowledgements}
The author is sincerely grateful to Yuji Terashima for fruitful discussions and encouragement. This work was supported in part by JSPS KAKENHI Grant Number JP25K06954. 

\subsection*{Declaration of AI Use}
The author used ChatGPT (OpenAI) and Claude (Anthropic) mainly during the final review before submission to edit the language, clarify the exposition, and help check the proofs. The author independently verified the mathematical arguments and conclusions and takes full responsibility for the manuscript.

\appendix
\section{A fact on free associative algebras}

\begin{lemma}{(cf.\cite[p.~34]{Reu93})}\label{lem:appendix1}
Let $a,b$ be monomials of an associative algebra over a field of characteristic $0$. Set $\ad(a)(b) = [a, b] = ab - ba$. Then, the following identity holds.
\[
\ad(a)^n(b) = \sum_{i+j=n} \binom{n}{i} (-1)^j a^i b a^j 
\]
\end{lemma}
\begin{proof}
    For completeness, we give a proof here. The case $n=1$ is clear. We now proceed by induction. Assume that the assertion holds for $n=k$.  
    By the induction hypothesis, 
    \begin{align*}
        &\ad(a)^{k+1}(b) = \ad(a) \sum_{i+j=k} \binom{k}{i} (-1)^j a^i b a^j\\
        &=  \sum_{i+j=k} \binom{k}{i} (-1)^j a^{i+1} b a^j + \sum_{i+j=k} \binom{k}{i} (-1)^{j+1} a^{i} b a^{j+1}\\
        &=  \sum_{i=0}^k  \binom{k}{i} (-1)^{k-i} a^{i+1} b a^{k-i} + \sum_{i=0}^k  \binom{k}{i} (-1)^{k+1-i} a^{i} b a^{k+1-i}\\
        &=  \sum_{i=1}^{k+1}  \binom{k}{i-1} (-1)^{k+1-i} a^{i} b a^{k+1-i} + \sum_{i=0}^k  \binom{k}{i} (-1)^{k+1-i} a^{i} b a^{k+1-i}\\
        &= \sum_{i=1}^k  \left(\binom{k}{i-1} + \binom{k}{i}\right) (-1)^{k+1-i} a^{i} b a^{k+1-i} + a^{k+1} b +(-1)^{k+1} b a^{k+1}\\
        &=  \sum_{i=1}^k \binom{k+1}{i}(-1)^{k+1-i} a^{i} b a^{k+1-i} +  a^{k+1} b +(-1)^{k+1} b a^{k+1}\\
        &= \sum_{i=0}^{k+1} \binom{k+1}{i}(-1)^{k+1-i} a^{i} b a^{k+1-i}.
    \end{align*}
    Here, Pascal's identity was used in the second-to-last equality. Therefore, the assertion holds for all $n\geq 1$ by induction.
\end{proof}

%\printbibliography
\bibliographystyle{amsalpha} 
\bibliography{hctc_elliptic.bib}

\end{document}